\documentclass[11pt,letterpaper]{article}
\usepackage[T1]{fontenc}
\usepackage[utf8]{inputenc}
\usepackage[english]{babel}
\usepackage{lmodern}
\usepackage[margin=1in]{geometry}
\usepackage{amsmath,amssymb,amsthm,mathtools}
\usepackage[authoryear,round]{natbib}
\usepackage{microtype}
\usepackage{enumitem}
\usepackage{booktabs}
\usepackage[title,titletoc]{appendix}
\usepackage{tikz}
\usetikzlibrary{arrows.meta,calc,decorations.pathreplacing}
\usepackage[hidelinks,unicode,bookmarksnumbered]{hyperref}
\usepackage{bookmark}
\usepackage{xcolor}

\newtheorem{theorem}{Theorem}[section]
\newtheorem{lemma}[theorem]{Lemma}
\newtheorem{proposition}[theorem]{Proposition}
\newtheorem{corollary}[theorem]{Corollary}
\newtheorem*{theoremA}{Theorem A}
\newtheorem*{theoremB}{Theorem B}
\theoremstyle{definition}

\newtheorem{problem}[theorem]{Problem}
\theoremstyle{remark}
\newtheorem{remark}[theorem]{Remark}
\numberwithin{equation}{section}

\newcommand{\doi}[1]{\href{https://doi.org/#1}{\texttt{doi:}\nolinkurl{#1}}}
\newcommand{\A}{\mathtt{A}}
\newcommand{\B}{\mathtt{B}}
\setlist[enumerate]{label=\textup{(\roman*)},leftmargin=2.1em,itemsep=2pt}
\newcommand{\parhead}[1]{\par\smallskip\noindent\textit{#1}\enspace}
\colorlet{cA}{blue!70!black}
\colorlet{cB}{red!70!black}
\colorlet{cC}{green!50!black}

\hypersetup{pdftitle={First in, last out: fair drafts along a line and in the long run},pdfauthor={Marcin Anholcer, Maciej Bartkowiak, Bartłomiej Bosek, Jarosław Grytczuk},pdfkeywords={fair division, drafts, picking sequences, EFX, Borda scores, snake draft}}

\begin{document}
\begin{center}
{\LARGE\bfseries First in, last out:\\[2pt] fair drafts along a line and in the long run\par}
\medskip
{\small\itshape 28 December 2026\par}
\bigskip\medskip
\begin{tabular}{@{}c@{}}
{\large Marcin Anholcer}\\
{\small Institute of Informatics and Quantitative Economics, Pozna\'n University of Economics and Business,}\\
{\small Pozna\'n, Poland, \texttt{marcin.anholcer@ue.poznan.pl}}\\[6pt]
{\large Maciej Bartkowiak}\\
{\small Doctoral School, Pozna\'n University of Economics and Business,}\\
{\small Pozna\'n, Poland, \texttt{maciej.bartkowiak@ue.poznan.pl}}\\[6pt]
{\large Bart\l omiej Bosek}\\
{\small Institute of Theoretical Computer Science, Faculty of Mathematics and Computer Science,}\\
{\small Jagiellonian University, Krak\'ow, Poland, \texttt{bartlomiej.bosek@uj.edu.pl}}\\[6pt]
{\large Jaros\l aw Grytczuk}\\
{\small Faculty of Mathematics and Information Science, Warsaw University of Technology,}\\
{\small Warsaw, Poland, \texttt{jaroslaw.grytczuk@pw.edu.pl}}
\end{tabular}
\end{center}

\begin{quote}
\small
\textbf{Abstract.} In a draft, agents take turns choosing their favourite remaining item. We ask how to fix the order before preferences are known. Agents value items by Borda scores and compare bundles along the edges of a graph. We require envy-freeness up to any item (EFX) for every profile of rankings.

We study two ways to extend a draft. For fixed $n\ge3$ with all pairs comparing, the least number $h$ of arbitrary deletions needed for fairness grows as the square root of the number of rounds. We determine its leading constant among permutation rounds. Giving one agent an extra run of turns improves that constant on every graph with at least three agents and an edge.

Keeping one deletion, we ask how long a draft can be when only neighbours compare. The maximum is $9n/2+O(\sqrt n)$ on both paths and cycles. Along most of the path, neighbours receive four and five items alternately. The blocks close in reverse order. A bound on the final interval gives the matching upper estimate. We also determine every feasible length on stars with at least 55 vertices. At the other extreme, with $n\ge5$ agents one must drop at least $\lceil n/2\rceil-2$ comparisons from the complete graph before $2n+1$ items become possible.

\medskip
\textbf{Funding:} This research was funded by the National Science Centre, Poland (grant number: 2023/51/B/HS4/00829).

\end{quote}

\section{Introduction}\label{sec:intro}

A draft assigns indivisible items by turns. The agent called on each turn takes her favourite remaining item. Examples include sports drafts and course allocation \citep{BudishCantillon2012}. The mechanism requires no preference reports and has been studied since the early work of \citet{KohlerChandrasekaran1971}.

Each agent ranks the $m$ items and adds their positive Borda scores $m,m-1,\ldots,1$ \citep{BaumeisterEtAl2017,DarmannKlamler2016}. Neighbours in a graph $G$ compare their bundles \citep{AbebeKleinbergParkes2017,PayanSenguptaViswanathan2023}. Envy-freeness up to any item (EFX) means that deleting \emph{any} one item from the neighbour's bundle removes envy \citep{CaragiannisEtAl2019}. An order is universal if this holds for every profile. Write $\sigma(G)$ for the set of attainable lengths.

With complete comparisons and $n\ge5$ agents, the longest universal draft has just $2n$ turns \citep[Theorem~7.5]{AnholcerEtAlDrafts}. The snake $1\,2\cdots n\,n\cdots2\,1$ attains this bound. What can we do when the draft must continue? We can allow more deletions, or keep one deletion and limit the comparisons. The two questions turn on the same feature of the order, the value left in the final turns.

\subsection*{Long drafts}
A fantasy league with twelve teams may draft for fifteen rounds. To measure how far a long draft falls short of EFX, call an allocation EF$h$X if each agent weakly prefers her own bundle to what remains of any neighbour's bundle after the removal of \emph{any} $h$ items, or of the whole bundle if it has fewer than $h$ items \citep{AkramiRezvanSeddighin2022}. Write $h_G(m)$ for the least $h$ for which some word of length $m$ guarantees EF$h$X for every Borda profile.

\begin{theoremA}
For $m\ge1$, if every component of $G$ has at least three vertices, then $\sqrt{m/(216n)}<h_G(m)\le\sqrt{2m/n}+2$.

Let $n\ge3$ and let $G$ have an edge. Among orders consisting of $T$ permutation rounds the least budget is $c_n\sqrt T+O(1)$. On $K_n$ the snake draft $(1\,2\cdots n)(n\cdots2\,1)\cdots$ needs $s_n\sqrt T+O(1)$ removals and round robin $(1\,2\cdots n)^T$ needs $r_n\sqrt T+O(1)$, where
\begin{equation}\label{eq:constants}
c_n=\sqrt{\frac{2(n-2)(n+1)}{n(n+2)}},\qquad s_n=\sqrt{\frac{2(n-2)}{n}},\qquad r_n=\sqrt{\frac{2(n-1)}{n}}.
\end{equation}
Allowing unequal bundle sizes gives the following bound on every graph $G$ on $n\ge3$ vertices.
\[
\limsup_{m\to\infty}\frac{h_G(m)}{\sqrt{m/n}}\le c_n\sqrt{\frac{n+2}{n+3}} .
\]
\end{theoremA}

Among rounds, the snake is within a factor $\sqrt{(n+2)/(n+1)}$ of optimal in the leading term. A single change of direction, timed to balance the two directions of envy, suffices to attain the optimal constant. Allowing one larger bundle improves it further, and the new constant is best possible for rounds followed by one extra run (Proposition~\ref{prop:onerun}). On $K_3$ with $4\,800$ items, $1\,591$ rounds followed by 27 extra turns for one agent suffice at budget 27. Any order of $1\,600$ complete rounds needs at least 29 deletions (Theorems~\ref{thm:sharp} and~\ref{thm:unequal}).

\subsection*{Local comparisons}
With one deletion, replacing the complete graph by a path more than doubles the leading term. Closing that path into a cycle leaves the leading term unchanged.

\begin{theoremB}
Every connected comparison graph $G$ on $n\ge200$ vertices satisfies $\max\sigma(G)<3n+3\alpha(G)+30\sqrt n$, where $\alpha(G)$ is the independence number. For the path $P_n$ with $n\ge14$ vertices, $\lfloor\frac92n\rfloor-12\in\sigma(P_n)$. For the cycle $C_n$ with $n\ge32$ vertices, $\lfloor\frac92n\rfloor-24-(n\bmod2)\in\sigma(C_n)$. Hence
\[
\max\sigma(P_n)=\tfrac92n+O(\sqrt n)\qquad\text{and}\qquad\max\sigma(C_n)=\tfrac92n+O(\sqrt n).
\]
\end{theoremB}

Why nine halves? Let $Q$ be the largest total number of items on an edge. In the last $\lfloor(m-Q)/3\rfloor+1$ turns, agents who pick at least twice form an independent set. A third pick can occur at only one leaf, whose neighbour then has no pick there. For long words the count is at most $n+\alpha(G)$. The same final interval bounds $Q$, since all but at most three picks of each agent have large chronological value. On a path $\alpha(P_n)=\lceil n/2\rceil$.

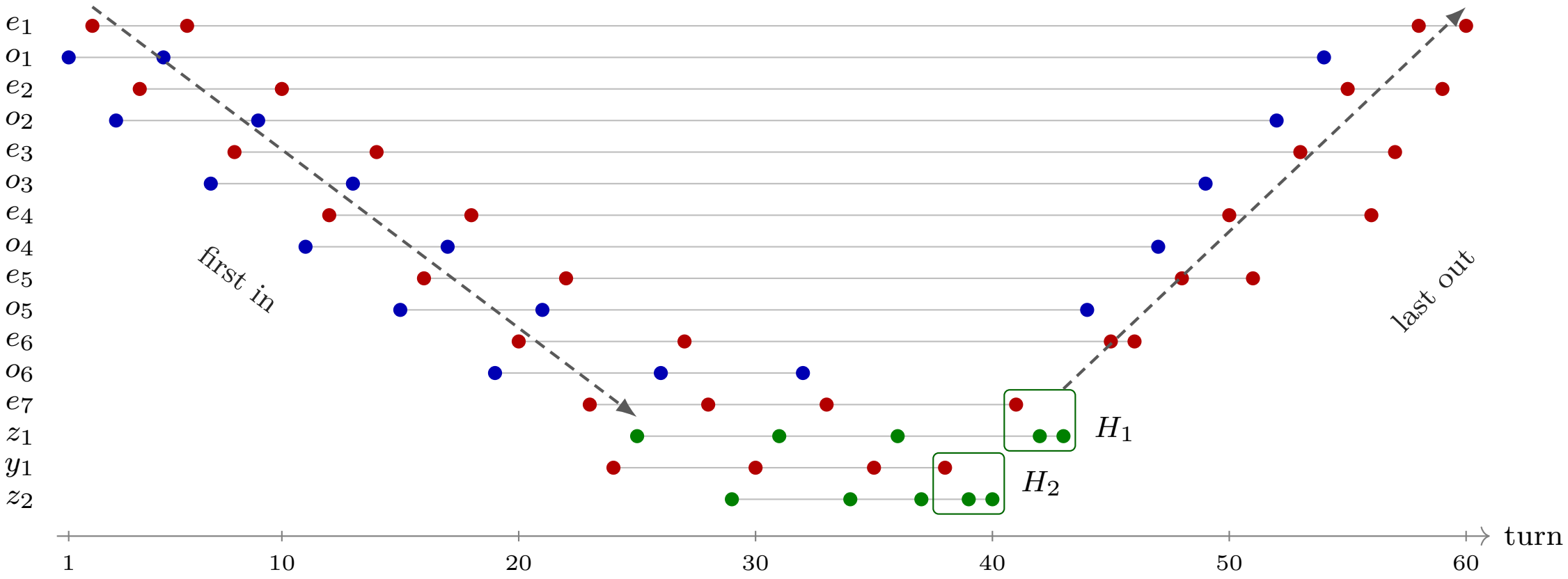
\begin{figure}[ht]
\centering
\begin{tikzpicture}[x=0.225cm,y=1cm]
\node[left] at (0.2,0.00) {\scriptsize $e_1$};
\draw[gray!50] (2,0.00) -- (60,0.00);
\foreach \t in {2,6,58,60}{\fill[cB] (\t,0.00) circle (1.9pt);}
\node[left] at (0.2,-0.30) {\scriptsize $o_1$};
\draw[gray!50] (1,-0.30) -- (54,-0.30);
\foreach \t in {1,5,54}{\fill[cA] (\t,-0.30) circle (1.9pt);}
\node[left] at (0.2,-0.60) {\scriptsize $e_2$};
\draw[gray!50] (4,-0.60) -- (59,-0.60);
\foreach \t in {4,10,55,59}{\fill[cB] (\t,-0.60) circle (1.9pt);}
\node[left] at (0.2,-0.90) {\scriptsize $o_2$};
\draw[gray!50] (3,-0.90) -- (52,-0.90);
\foreach \t in {3,9,52}{\fill[cA] (\t,-0.90) circle (1.9pt);}
\node[left] at (0.2,-1.20) {\scriptsize $e_3$};
\draw[gray!50] (8,-1.20) -- (57,-1.20);
\foreach \t in {8,14,53,57}{\fill[cB] (\t,-1.20) circle (1.9pt);}
\node[left] at (0.2,-1.50) {\scriptsize $o_3$};
\draw[gray!50] (7,-1.50) -- (49,-1.50);
\foreach \t in {7,13,49}{\fill[cA] (\t,-1.50) circle (1.9pt);}
\node[left] at (0.2,-1.80) {\scriptsize $e_4$};
\draw[gray!50] (12,-1.80) -- (56,-1.80);
\foreach \t in {12,18,50,56}{\fill[cB] (\t,-1.80) circle (1.9pt);}
\node[left] at (0.2,-2.10) {\scriptsize $o_4$};
\draw[gray!50] (11,-2.10) -- (47,-2.10);
\foreach \t in {11,17,47}{\fill[cA] (\t,-2.10) circle (1.9pt);}
\node[left] at (0.2,-2.40) {\scriptsize $e_5$};
\draw[gray!50] (16,-2.40) -- (51,-2.40);
\foreach \t in {16,22,48,51}{\fill[cB] (\t,-2.40) circle (1.9pt);}
\node[left] at (0.2,-2.70) {\scriptsize $o_5$};
\draw[gray!50] (15,-2.70) -- (44,-2.70);
\foreach \t in {15,21,44}{\fill[cA] (\t,-2.70) circle (1.9pt);}
\node[left] at (0.2,-3.00) {\scriptsize $e_6$};
\draw[gray!50] (20,-3.00) -- (46,-3.00);
\foreach \t in {20,27,45,46}{\fill[cB] (\t,-3.00) circle (1.9pt);}
\node[left] at (0.2,-3.30) {\scriptsize $o_6$};
\draw[gray!50] (19,-3.30) -- (32,-3.30);
\foreach \t in {19,26,32}{\fill[cA] (\t,-3.30) circle (1.9pt);}
\node[left] at (0.2,-3.60) {\scriptsize $e_7$};
\draw[gray!50] (23,-3.60) -- (41,-3.60);
\foreach \t in {23,28,33,41}{\fill[cB] (\t,-3.60) circle (1.9pt);}
\node[left] at (0.2,-3.90) {\scriptsize $z_1$};
\draw[gray!50] (25,-3.90) -- (43,-3.90);
\foreach \t in {25,31,36,42,43}{\fill[cC] (\t,-3.90) circle (1.9pt);}
\node[left] at (0.2,-4.20) {\scriptsize $y_1$};
\draw[gray!50] (24,-4.20) -- (38,-4.20);
\foreach \t in {24,30,35,38}{\fill[cB] (\t,-4.20) circle (1.9pt);}
\node[left] at (0.2,-4.50) {\scriptsize $z_2$};
\draw[gray!50] (29,-4.50) -- (40,-4.50);
\foreach \t in {29,34,37,39,40}{\fill[cC] (\t,-4.50) circle (1.9pt);}
\draw[gray,->] (0.5,-4.85) -- (61,-4.85) node[right,black] {\scriptsize turn};
\foreach \t in {1,10,20,30,40,50,60}{\draw[gray] (\t,-4.8) -- (\t,-4.9) node[below,black] {\tiny\t};}
\draw[cC!80!black,rounded corners=1.5pt,thin] (37.5,-4.06) rectangle (40.5,-4.64);
\draw[cC!80!black,rounded corners=1.5pt,thin] (40.5,-3.46) rectangle (43.5,-4.04);
\node[right,font=\scriptsize] at (40.6,-4.35) {$H_2$};
\node[right,font=\scriptsize] at (43.7,-3.83) {$H_1$};
\draw[densely dashed,thick,gray!70!black,-{Latex[length=2mm]}] (2,0.18) -- (25,-3.72);
\draw[densely dashed,thick,gray!70!black,-{Latex[length=2mm]}] (43,-3.45) -- (60,0.18);
\node[gray!30!black,font=\scriptsize,rotate=-37] at (8.2,-2.4) {first in};
\node[gray!30!black,font=\scriptsize,rotate=46] at (58.6,-2.5) {last out};
\end{tikzpicture}
\caption{A universal word of length $60$ on the $16$-vertex path $e_1,o_1,e_2,\dots,e_7,z_1,y_1,z_2$ (Section~\ref{sec:paths}). Blue, red and green mark agents with three, four and five items, respectively. The boxes show the chain closing in the order $H_2,H_1$. In the initial segment the intervals can cross. For instance, $o_1$ starts and finishes before $e_1$. The last three turns of $e_1$ give equality in~\eqref{eq:turn-sum}, since $6+58+60=2m+4$.}
\label{fig:wave}
\end{figure}

The path construction in Figure~\ref{fig:wave} explains the matching lower bound. After an initial segment of the path, each new pair of neighbours receives four and five items, adding nine turns. The chain opens in one direction and its blocks finish in reverse order. Each comparison reduces to one inequality involving the last three turns of the agent with the larger bundle (Corollary~\ref{cor:interlaced}). Moving one block along the chain adds at most six to the position of the third turn of a five-item agent, and adds three to the chronological value of each of her last two turns.

The same upper bound for trees depends on how many vertices a maximum matching misses (Corollary~\ref{cor:families}). A star behaves differently. Its centre's second pick divides the draft into two parts. Counting the late turns of the leaves gives two intervals of feasible lengths, separated by a gap of order $n$ (Theorem~\ref{thm:starspectrum}). Close to the complete graph, admitting $2n+1$ items costs at least $\lceil n/2\rceil-2$ comparisons, and in the extremal case they all involve one agent (Theorem~\ref{thm:drop}). On four vertices, $K_4$ with one edge removed admits $12$ items but excludes $11$ (Section~\ref{sec:small}).

\subsection*{Related work}
Picking sequences go back to \citet{KohlerChandrasekaran1971}, who studied optimal play in sequential selection games, and \citet{BramsStraffin1979} showed that strategic behaviour in sports drafts can leave every team worse off. \citet{BouveretLang2011} proposed picking sequences as an elicitation-free protocol. Their welfare, efficiency and manipulability were studied by \citet{KalinowskiNarodytskaWalsh2013,KalinowskiNarodytskaWalshXia2013}, \citet{BouveretLang2014}, \citet{AzizWalshXia2015}, \citet{AzizKalinowskiWalshXia2016} and \citet{BeynierEtAl2019Sequenceability}, and weighted and recursively balanced sequences by \citet{ChakrabortySchmidtKraepelinSuksompong2021} and \citet{CelineSuksompongYuen2026}. Balanced alternation and the snake draft are discussed by \citet{BramsTaylor1999}, \citet{LevineStange2012} and \citet{ChernulichYenmez2026}, and repeated palindromes with Borda scores by \citet{DarmannKlamler2016}. Order effects in sports, which motivate alternation rules such as the Thue--Morse order, are documented by \citet{ApesteguiaPalaciosHuerta2010} and \citet{PalaciosHuerta2012}. These works evaluate given orders for given preferences, or under strategic play; we ask for orders whose fairness holds for every profile.

EFX was introduced by \citet{CaragiannisEtAl2019}. Its existence is known for three agents \citep{ChaudhuryGargMehlhorn2024} and is a central open problem in general \citep{PlautRoughgarden2020,AkramiEtAl2025,Mahara2024}; see the surveys of \citet{AmanatidisEtAl2023} and \citet{AzizLiMoulinWu2022}. EF$h$X, usually written EF$k$X, was considered by \citet{AkramiRezvanSeddighin2022}; approximations are due to \citet{FilosRatsikasKalantzisWang2026} and \citet{AmanatidisEtAl2026}. Envy along a graph was introduced by \citet{AbebeKleinbergParkes2017} and studied for EFX by \citet{PayanSenguptaViswanathan2023}. For four agents on a cycle an EFX allocation always exists \citep{Li2026}. See also \citet{BeynierEtAl2019Local}, \citet{BredereckKaczmarczykNiedermeier2022} and \citet{EibenGanianHammOrdyniak2023}. Related allocation problems include course allocation \citep{Budish2011,BudishCantillon2012} and the maximisation of Nash social welfare \citep{DarmannSchauer2015}.

\parhead{Organisation.} Section~\ref{sec:model} develops the tools for comparing two bundles. Section~\ref{sec:budget} studies the cost of extending a draft, first in rounds and then in arbitrary orders. Section~\ref{sec:local} keeps one deletion and varies the comparison graph. Appendix~\ref{app:final} gives the counting arguments for the last turns, and Appendix~\ref{app:stars} rules out the remaining lengths on stars. Appendix~\ref{app:snake} compares the snake draft with the optimal order of rounds.

\section{Model and tools}\label{sec:model}

\subsection{Drafts and fairness}
We use the notation of \citet{AnholcerEtAlDrafts}. There are $n$ agents and $m$ items; a \emph{positive-Borda profile} gives every agent a bijection from the items onto $\{1,\dots,m\}$, and values are additive. A \emph{word} $W=w_1\cdots w_m$ is a picking order: at turn $t$ agent $w_t$ takes her most valuable remaining item, called \emph{item $t$}. Agent $i$ receives $X_i=\{t:w_t=i\}$, of size $b_i$, with turns $p_i(1)<\dots<p_i(b_i)$ and last turn $d_i$. In Section~\ref{sec:paths} we also write $x^r=p_x(r)$. The \emph{chronological value} of turn $t$ is $c(t)=m+1-t$, $c(S)=\sum_{t\in S}c(t)$, and $F_a=c(X_a)$.

An ordered pair of neighbours in the comparison graph $G$ is an \emph{arc} $i\to j$. For $h\ge0$ the \emph{EF$h$X defect} of the arc is $v_i(X_j)-v_i(E)-v_i(X_i)$, where $E$ consists of the $\min\{h,b_j\}$ items of $X_j$ least valuable to $i$; let $\delta^h_{ij}(W)$ be its maximum over all positive-Borda profiles, and $\delta_{ij}=\delta^1_{ij}$. The word is \emph{$h$-universal} for $G$ if $\delta^h_{ij}(W)\le0$ for every arc with $X_j\ne\varnothing$, and \emph{universal} if it is $1$-universal. The \emph{length spectrum} $\sigma(G)$ is the set of lengths of universal words. A word universal for $G$ is universal for every spanning subgraph of $G$. The item taken at turn $p$ is worth at least $c(p)$ to the agent who takes it (\emph{chronological floor}; Lemma~2.3 of \citealt{AnholcerEtAlDrafts}).

\parhead{What the assumptions buy.} Sincere picking is used throughout. Under EF1 one may delete a neighbour's most valuable item \citep{CaragiannisEtAl2019}. Under EF$h$X even deleting the $h$ least valuable must suffice, giving envy-freeness at $h=0$ and EFX at $h=1$. The order $\A\B\B\A$ always gives EFX under positive Borda. With unrestricted additive values it can fail, since $\B$ may value the first item above all the others together.

\subsection{The exact defect}
Fix an arc $i\to j$ with $X_j\ne\varnothing$ and $h\ge0$, and let $D^h_j$ be the set of the last $\min\{h,b_j\}$ turns of $j$. Give turn $t$ the weight $\varepsilon(t)=-1$ if $t\in X_i$, $\varepsilon(t)=+1$ if $t\in X_j\setminus D^h_j$, and $\varepsilon(t)=0$ otherwise, and let $H(y)=\sum_{t\le y}\varepsilon(t)$ be the \emph{walk} of the arc. Turns outside $X_i\cup X_j$ are \emph{third-party} turns; the \emph{lift gain} of such a turn $g$ is $\lambda^h_{ij}(g)=\max_{y\ge g}H(y)-H(g)\ge0$.

\begin{theorem}[{Exact defect; \citealt[Theorem~2.7]{AnholcerEtAlDrafts}}]\label{thm:exact}
For every word, every arc $i\to j$ with $X_j\ne\varnothing$ and every $h\ge0$,
\[
\delta^h_{ij}(W)=F_j-F_i-c(D^h_j)+\sum_{g\notin X_i\cup X_j}\lambda^h_{ij}(g).
\]
Equivalently,
\begin{equation}\label{eq:walkform}
\delta^h_{ij}(W)=\sum_{t\in X_i\cup X_j}H(t)+\sum_{g\notin X_i\cup X_j}\ \max_{y\ge g}H(y).
\end{equation}
\end{theorem}
The second form follows from the first because $F_j-F_i-c(D^h_j)=\sum_t\varepsilon(t)c(t)=\sum_{y=1}^mH(y)$, by summation by parts.

\begin{remark}[Checking an order]\label{prop:verify}
Formula~\eqref{eq:walkform} is evaluated by one pass over the word, so all defects of a word of length $m$ on $G$ can be computed in $O(m\,|E(G)|)$ time. Removing more items can only decrease a defect.
\end{remark}

When $b_j=b_i+h$, the walk ends at zero. In that case the position of a single late pick can already certify a violation.

\begin{lemma}[{Dominance, \citealt[Corollary~6.2(c)]{AnholcerEtAlDrafts}}]\label{lem:dominance}
Let $b_i=k$, $b_j=k+h$, $h\ge0$. If $p_j(r)<p_i(r)$ for some $1\le r\le k$, then
\[
\delta^h_{ij}(W)\ge p_i(r)-r^2-(k-r)^2 .
\]
\end{lemma}
Thus in a universal word, when $b_j=k+1$ and $b_i=k$, agent $j$ can take her $r$-th item before $i$ takes hers only if $p_i(r)\le r^2+(k-r)^2$. For instance, if $k=3$ this requires $p_i(2)\le5$ for the second pick.

\subsection{Pair budgets and late picks}\label{sec:tools}
Adding the defects in the two directions of an edge cancels the chronological values of the bundles. The deleted items must therefore pay for all the lift gains on that edge.

\begin{corollary}[{Pair budget; \citealt[Corollary~2.8]{AnholcerEtAlDrafts}}]\label{cor:budget}
Let $\{i,j\}$ be an edge with $X_i,X_j\ne\varnothing$ and both arcs $h$-universal, and let the \emph{charge} of a third-party turn $g$ be $\kappa(g)=\lambda^h_{ij}(g)+\lambda^h_{ji}(g)$. Then $\sum_g\kappa(g)\le c(D^h_i)+c(D^h_j)$. The following lower bounds hold.
\begin{enumerate}[label=\textup{(\alph*)}]
\item \emph{Next-turn charge.} If the first turn of $X_i\cup X_j$ after $g$ is not in $D^h_i\cup D^h_j$, then $\kappa(g)\ge1$.
\item \emph{Cut charge.} If $h=1$, then for every turn $s\ge g$, with $N_a=|X_a\cap(s,m]|$,
\[
\kappa(g)\ge N_i-N_j-\bigl|\{d_i\}\cap(g,m]\bigr|-\bigl|\{d_j\}\cap(g,s]\bigr|.
\]
\end{enumerate}
\end{corollary}

For one deletion we also use two bounds from Corollary~6.2(a,b) of \citet{AnholcerEtAlDrafts}. Write $I_{a,t}$ for the number of pairs $(p,q)$ with $p$ among the first $a$ turns of $i$, $q$ among the first $t$ turns of $j$ and $q<p$.

\parhead{Count gap.} If $b_i=p$ and $b_j\ge p+d+1$ with $d\ge0$, then
\[
\delta_{ij}\ge dm-p^2-2pd-\tbinom d2+2I_{p,p+d}.
\]
In particular, in a universal word $b_j\ge p+2$ forces $m\le p(p+2)$.

\parhead{Late-pick witness.} If $1\le r\le b_i$, $b_j\ge r+1$ and $p_j(r)<p_i(r)$, then
\begin{equation*}\tag{$W_r$}
\delta_{ij}\ge\sum_{s=r}^{b_i}p_i(s)-(b_i-r)(m+1)-r^2+2I_{r-1,r}.
\end{equation*}
We will use the extra two points from a single such pair in the proof for stars.

\subsection{Matching surviving items}
To prove that a comparison holds, we can match each surviving item to an earlier pick of the observer. If one item remains unmatched, the chronological floor bounds the value of the observer's unused picks.

\begin{lemma}[Matching]\label{lem:matching}
Let $i\to j$ be an arc, $h\ge0$, and $r=b_j-h\ge1$; write $p_s=p_i(s)$ and $q_s=p_j(s)$.
\begin{enumerate}[label=\textup{(\alph*)}]
\item If $b_i\ge r-1$ and $p_s<q_{s+1}$ for $1\le s\le r-1$, then $\delta^h_{ij}\le m-r+1-\sum_{s=r}^{b_i}c(p_s)$.
\item If $b_i\ge r$ and $p_s<q_s$ for $1\le s\le r$, then $\delta^h_{ij}\le-r$.
\end{enumerate}
\end{lemma}
\begin{proof}
After the removal of any $h$ items, $r$ items of $j$ survive; call them $g_1<\dots<g_r$ in turn order, so that $g_s\ge q_s$. If $p_s<g_{s'}$, the item $g_{s'}$ was available at turn $p_s$, so $i$ values item $p_s$ at least one point higher. In (a), match $g_{s+1}$ with $p_s$ for $s<r$; the unmatched survivor $g_1$ is worth at most $m$, and the own items $p_s$ with $s\ge r$ are worth at least $c(p_s)$ by the chronological floor. In (b), match $g_s$ with $p_s$ for $s\le r$.
\end{proof}

\section{Long drafts with and without rounds}\label{sec:budget}
A \emph{permutation-round word} is a prefix of a concatenation $\pi_1\pi_2\cdots$ of permutations of the agents; the orders may differ between rounds. Write $u_i(t)$ for the position of $i$ in $\pi_t$. We first optimise over complete rounds using the positions $u_i(t)$. We then show what can be gained by giving one agent extra turns.

\begin{lemma}[Round formula]\label{lem:rounds}
Let $W=\pi_1\cdots\pi_T$, let $i\to j$ be an arc and $0\le h<T$. Put $K=T-h$, $C=n\binom{h+1}2$,
\[
A_{ij}=\bigl|\{t\le K:u_j(t)<u_i(t)\}\bigr|,\qquad S_i=\sum_{t=K+1}^T\bigl(u_i(t)-1\bigr),
\]
and, if $A_{ij}>0$, let $b_{ij}$ be the last round counted in $A_{ij}$ and $R_{ij}=(n-2)(b_{ij}-1)+u_i(b_{ij})-2$; if $A_{ij}=0$, let $R_{ij}=0$. Then
\[
\delta^h_{ij}(W)=2A_{ij}-K+R_{ij}+S_i-C .
\]
\end{lemma}
\begin{proof}
The deleted turns of $j$ are those in the last $h$ rounds. So the walk $H$ of the arc is $0$ at the end of every round $t\le K$; inside such a round it is $+1$ between the turns of $j$ and $i$ if $j$ comes first and $-1$ between the turns of $i$ and $j$ otherwise. In round $K+s$ it equals $-(s-1)$ before the turn of $i$ and $-s$ from it on. Now evaluate~\eqref{eq:walkform}. The turns of $i$ and $j$ in rounds $t\le K$ contribute $+1$ or $-1$ per round, together $2A_{ij}-K$. A third-party turn $g$ in a round $t\le K$ has $\max_{y\ge g}H(y)=1$ if it precedes the turn of $i$ in round $b_{ij}$, and $0$ otherwise; there are $R_{ij}$ turns of the first kind. In the last $h$ rounds the walk does not increase, so every turn contributes $H$ itself, and round $K+s$ contributes $-(s-1)(u_i-1)-s(n-u_i+1)=(u_i-1)-sn$. Summing over $s$ gives $S_i-C$.
\end{proof}

\begin{theorem}[Round robin and arbitrary orders of rounds]\label{thm:rounds}
Let $n\ge2$, $m=nk+r$ with $0\le r<n$, and $h\ge0$. Every permutation-round word of length $m$ is $h$-universal on $K_n$, and hence on every graph, if
\[
n\binom{h+1}2\ge(n-1)k\quad(r=0),\qquad n\binom h2+(h-1)r\ge(n-1)k\quad(r>0).
\]
For the length-$m$ prefix of round robin $(1\,2\cdots n)(1\,2\cdots n)\cdots$ on $K_n$, the applicable inequality is also necessary. Thus each inequality is sharp over all orders of rounds.
\end{theorem}
\begin{proof}
Fix an arc $i\to j$ and suppose $b_j>h$, so that $a=b_j-h\ge1$ items are retained. The $s$-th turn of $i$ lies in round $s$ and the $(s+1)$-st turn of $j$ in round $s+1$, so Lemma~\ref{lem:matching}(a) applies. Keep only the own turns of the rounds $a,\dots,k$; there are $L=k+1-a$ of them, and the one in round $t$ is worth at least $c(nt)=n(k-t)+r+1$. Hence
\[
\delta^h_{ij}\le m-(a-1)-\sum_{t=a}^kc(nt)=m-k-rL-n\binom L2 .
\]
Since $b_j\le k+\mathbf 1_{r>0}$, we have $L\ge h+\mathbf 1_{r=0}$, and the bound is nonincreasing in $L$. Substitution gives the stated sufficient conditions.

For necessity take the round-robin prefix and the arc $n\to1$. If $h\ge b_1$, all target items can be removed and the inequality holds directly. Otherwise let every agent rank the items in chronological order. Agent $1$'s first surviving item is worth $m$. Each subsequent survivor, at turn $nt+1$ for $1\le t<a$, is worth exactly one less than the item of agent $n$ at turn $nt$. Agent $n$ has precisely $k$ turns, so equality holds in the display. Also $L=h+1$ for $r=0$ and $L=h$ for $r>0$. Thus failure of either applicable inequality gives positive defect on this arc.
\end{proof}

Let $h_{\rm RR}(k)$ be the least $h$ with $n\binom{h+1}2\ge(n-1)k$. On $K_n$, round robin with $k$ rounds needs exactly $h_{\rm RR}(k)=r_n\sqrt k+O(1)$ removals, and every permutation-round word of length $m$ works with $h_{\rm RR}(\lfloor m/n\rfloor)+1\le\sqrt{2m/n}+2$, since $h_{\rm RR}(k)\le\lceil\sqrt{2k}\,\rceil$.

\subsection{The snake draft}
The snake draft alternates between a permutation and its reversal. We label agents in the order of the first round, so the word is $\pi\bar\pi\pi\bar\pi\cdots$ with $\pi=(1,2,\dots,n)$.

\begin{theorem}[The snake draft]\label{thm:snake}
Let $n\ge2$, $T\ge2$ and $0\le h\le T-2$, and let $G$ be a graph in which agents $1$ and $n$ have neighbours. The snake draft with $T$ rounds is $h$-universal for $G$ if and only if
\[
n\binom{h+1}2\ \ge\ (n-2)(T-h)+(n-1)\Bigl\lfloor\frac h2\Bigr\rfloor+\varepsilon,
\]
where $\varepsilon=0$ if $h$ and $T$ are even and $\varepsilon=1$ otherwise. Consequently, if $n\ge3$ and $T\ge6$, the least such $h$ lies in the interval $(s_n\sqrt T-2,\ \lceil s_n\sqrt T\,\rceil]$.
\end{theorem}
\begin{proof}
Let $K=T-h\ge2$, and let $o$ and $e$ be the numbers of odd and even rounds among $K+1,\dots,T$. Then $u_i(t)=i$ in odd rounds and $n+1-i$ in even rounds, and $S_i=o(i-1)+e(n-i)$. We apply Lemma~\ref{lem:rounds}.

If $i<j$, then $j$ precedes $i$ exactly in the even rounds, so $A_{ij}=\lfloor K/2\rfloor\ge1$, $b_{ij}=2\lfloor K/2\rfloor$ and $u_i(b_{ij})=n+1-i$. The defect is a function of $i$ alone with slope $o-e-1\le0$, so its maximum is attained at $i=1$, for every neighbour $j$ of agent $1$:
\[
\delta^h_{1j}=(n-1)\bigl(2\lfloor K/2\rfloor+e\bigr)-K-C .
\]
If $i>j$, then $j$ precedes $i$ in the odd rounds, $A_{ij}=\lceil K/2\rceil$, $b_{ij}=2\lceil K/2\rceil-1$ and $u_i(b_{ij})=i$; now the slope is $o-e+1\ge0$, and the maximum is attained at $i=n$:
\[
\delta^h_{nj}=(n-1)\bigl(2\lceil K/2\rceil+o\bigr)-(n-2)-K-C .
\]
If $K$ is even, then $(o,e)=(\lceil h/2\rceil,\lfloor h/2\rfloor)$; if $K$ is odd, then $(o,e)=(\lfloor h/2\rfloor,\lceil h/2\rceil)$. In all four cases the larger of the two expressions is $(n-2)K+(n-1)\lfloor h/2\rfloor+\varepsilon-C$, which proves the criterion.

For the estimate put $x=s_n\sqrt T$, so that $nx^2/2=(n-2)T$, and let $f(h)$ be the left side minus the right side of the criterion; $f$ is increasing. Since $(n-1)\lfloor h/2\rfloor+\varepsilon\le(n-1)h/2+1$, at $h=\lceil x\rceil$ we get $f(h)\ge nh^2/2+(n-\tfrac32)h-1-(n-2)T>0$, and $h\le T-2$ because $T\ge6$. Conversely $f(h)\le nh^2/2+(n-\tfrac32)h+\frac{n-1}2-(n-2)T$, and at $h=x-2$ the right side equals $-(n+\frac32)x+\frac{n+5}2<0$ for $x\ge1$.
\end{proof}

\subsection{The best order of rounds}
Let $H_G(T)$ be the least $h$ for which some concatenation of $T$ permutation rounds is $h$-universal for $G$. Put $\beta_n=(n-2)(n+1)/(n+2)$, so that $c_n^2=2\beta_n/n$. To attain the optimal leading constant we use \emph{two-phase words} $\pi^a\bar\pi^{T-a}$, with $a$ forward rounds followed by $T-a$ reversed rounds.

\begin{theorem}[The optimal constant for rounds]\label{thm:sharp}
Let $n\ge3$ and let $G$ have an edge. Every $h$-universal concatenation of $T$ permutation rounds with $0\le h<T$ satisfies
\begin{equation}\label{eq:sharp-lower}
n\binom{h+1}2\ \ge\ \beta_n(T-h)-(n-2)+\frac{2h}{n+2}.
\end{equation}
Let $h_L(T)$ be the least $h\ge0$ satisfying~\eqref{eq:sharp-lower}. If $T\ge\max\{5,(n+4)/4\}$, then $h_L(T)\le H_G(T)\le h_L(T)+1$, some two-phase word is $(h_L(T)+1)$-universal on $K_n$, and $c_n\sqrt T-\frac32<h_L(T)\le\lceil c_n\sqrt T\,\rceil$. In particular $|H_G(T)-c_n\sqrt T|<2$.

For every $1\le T\le92$ the snake draft is $(H_G(T)+1)$-universal for $G$. This fails in general at $T=93$, even with four agents and just one edge.
\end{theorem}
\begin{proof}
We prove the bounds on $H_G(T)$ here. Appendix~\ref{app:snake} proves the assertion for $T\le92$ and gives the counterexample at $T=93$.

\emph{Lower bound.} Put $C=n\binom{h+1}2$. Fix an edge and name its endpoints so that $j$ precedes $i$ in round $K=T-h$, and let $a$ be the number of the first $K$ rounds in which $i$ precedes $j$; so $0\le a\le K-1$. Then $A_{ij}=K-a$, $b_{ij}=K$ and $R_{ij}\ge(n-2)(K-1)$, while $A_{ji}=a$ and $R_{ji}\ge(n-2)(a-1)$, also if $a=0$. Lemma~\ref{lem:rounds} gives
\[
\delta^h_{ij}\ge(n-1)K-2a-(n-2)+S_i-C,\qquad\delta^h_{ji}\ge na-K-(n-2)+S_j-C .
\]
In each of the last $h$ rounds the two positions differ, so $n(u_i-1)+2(u_j-1)\ge2$ and $nS_i+2S_j\ge2h$. Adding $n$ times the first inequality and twice the second, the terms with $a$ cancel, and since both defects are nonpositive,
\[
0\ge(n-2)(n+1)K-(n+2)(n-2)+2h-(n+2)C,
\]
which is~\eqref{eq:sharp-lower}.

\emph{Two phases.} Label the agents in the order of $\pi$. For $n\ge2$, $1\le h<T$ and $1\le a<T-h$, the largest EF$h$X defect of $\pi^a\bar\pi^{T-a}$ on $K_n$ is
\begin{equation}\label{eq:two-phase}
\max\bigl\{(n-1)T-2a-C,\ na-T+(n-1)h+2-n-C\bigr\},\qquad C=n\tbinom{h+1}2 .
\end{equation}

Put $K=T-h$. If $i<j$, then $A_{ij}=K-a$, $b_{ij}=K$, $R_{ij}=(n-2)K+1-i$ and $S_i=h(n-i)$, and Lemma~\ref{lem:rounds} gives $(n-1)K-2a+1-i+h(n-i)-C$, maximal at $i=1$. If $i>j$, then $A_{ij}=a=b_{ij}$, $R_{ij}=(n-2)(a-1)+i-2$ and $S_i=h(n-i)$, which gives $na-K-n+i+h(n-i)-C$, maximal at $i=2$.

\emph{Upper bound.} Let $f(h)$ be $n+2$ times the difference between the left and right sides of~\eqref{eq:sharp-lower}. It is increasing for $h\ge-\frac12$. For $T\ge5$ one checks $f(T-3)\ge0$ and $f(0)<0$, so $1\le h_L(T)\le T-3$. Put $h=h_L(T)+1$ and $C=n\binom{h+1}2$. From $f(h_L(T))\ge0$ we get $C\ge\beta_nT+\frac{3n+4}{n+2}h_L(T)+2$. By~\eqref{eq:two-phase}, $\pi^a\bar\pi^{T-a}$ is $h$-universal on $K_n$ if $a$ is an integer with $1\le a\le T-h-1$ in the real interval $I$ with ends $L=((n-1)T-C)/2$ and $R=(T-(n-1)h+n-2+C)/n$. Now
\[
2n(R-L)=(n+2)C-(n-2)(n+1)T-2(n-1)h+2(n-2)\ge(n+6)h_L(T)+2n+2>2n ,
\]
$R\ge(T+n-2)/n\ge1$ because $C\ge(n-1)h$, and $L\le T-h-1$ because this is equivalent to $(n-3)T+2h+2\le C$, which follows from $\beta_n-(n-3)=4/(n+2)$ and $4T+n\ge2n+4$. Hence such an integer $a$ exists.

\emph{The constant.} Let $x=c_n\sqrt T$, so that $nx^2/2=\beta_nT$. At $h=\lceil x\rceil$ the first term of $f$ is at least $(n+2)\beta_nT=(n-2)(n+1)T$, which cancels the term with $T$, and the remaining terms are nonnegative; so $h_L(T)\le\lceil x\rceil$. At the real value $h=x-\frac32$ a direct computation gives $f=-(3n+4)x+(18n+16-n^2)/8<0$ for $x\ge\frac32$, so $h_L(T)>x-\frac32$ (trivially if $x<\frac32$).
\end{proof}

Thus the snake draft is asymptotically within a factor $s_n/c_n=\sqrt{(n+2)/(n+1)}$ of optimal. Further changes of direction can save one more deletion. By Lemma~\ref{lem:rounds} the word $(123)^5(321)^3(123)(321)$ is $2$-universal on $K_3$, whereas every two-phase word with ten rounds needs at least three. Indeed, for $1\le a<8$, formula~\eqref{eq:two-phase} would require $2a\ge11$ and $3a\le16$. For $a\ge8$ the first eight rounds alone contribute $16$ on $3\to1$ after relabelling, against $C=9$ in Lemma~\ref{lem:rounds}. The constant order is included up to relabelling.

\subsection{Arbitrary words}
For arbitrary words we obtain a lower bound by counting picks in a final interval.

\begin{theorem}[Order of the optimal budget]\label{thm:budget}
Let $h_G(m)$ be the least $h$ such that some word of length $m\ge1$ is $h$-universal for $G$. If every component of $G$ has at least three vertices, then
\[
\sqrt{m/(216n)}<h_G(m)\le\sqrt{2m/n}+2 .
\]
Otherwise $h_G(m)\le1$ for every $m$.
\end{theorem}
\begin{proof}
Theorem~\ref{thm:rounds} gives the upper bound. If every component has at least three vertices, then $h=h_G(m)\ge1$ by Theorem~4.7 of \citet{AnholcerEtAlDrafts}. Proposition~\ref{prop:linear-h} in Appendix~\ref{app:final} gives $m<216h^2n$ since $\alpha(G)\le n-1$ and $2h+1\le3h$. This bound is immediate for $m<72h+24$. The last assertion follows from Corollary~5.5 of \citet{AnholcerEtAlDrafts}.
\end{proof}

Giving one agent $h$ extra turns after $T$ rounds improves the leading constant. After $h$ deletions, each other agent still compares her $T$ items with just $T$ survivors.

\begin{theorem}[One larger bundle]\label{thm:unequal}
Let $n\ge3$ and
\[
\gamma_n=\sqrt{\frac{2(n-2)(n+1)}{n(n+3)}}=c_n\sqrt{\frac{n+2}{n+3}} .
\]
For every $T\ge12$ and $h=\lceil\gamma_n\sqrt T\,\rceil$ some word of length $nT+h$ is $h$-universal for $K_n$. Consequently, for every graph $G$ on $n$ vertices,
\[
\limsup_{m\to\infty}\frac{h_G(m)}{\sqrt{m/n}}\le\gamma_n<c_n .
\]
\end{theorem}
\begin{proof}
Let $b=\lfloor T/n\rfloor$ and $K=T-h$, and assume $K\ge b+2$. Let $S_t$ be $1\,2\cdots(n-1)$ for odd $t$ and its reversal for even $t$. Consider the word
\[
W=\rho_1\rho_2\cdots\rho_T\,n^h,\qquad \rho_t=n\,S_t\ \ (t\le b),\qquad \rho_t=S_t\,n\ \ (t>b).
\]
We bound the defects with~\eqref{eq:walkform}.

\emph{Arcs $i\to n$.} The $h$ last turns of $n$ are removed, so all her turns in the rounds are retained. The walk returns to $0$ after every round. Inside round $t$ it is $1$ between the turns of $n$ and $i$ if $t\le b$, and $-1$ between the turns of $i$ and $n$ if $t>b$. After round $T$ it stays at $0$. Hence the turns of $i$ and $n$ contribute $b-(T-b)$. If $b>0$, a third-party turn contributes $1$ exactly when it precedes the turn of $i$ in round $b$. There are at most $(n-2)b$ such turns. For $b=0$ all third-party contributions are zero. Thus $\delta^h_{in}\le nb-T\le0$.

\emph{Arcs $n\to j$.} The turns of $j$ in the first $K$ rounds are retained. In these rounds the turns of $n$ and $j$ contribute $-b+(K-b)$. Since $n$ is last in round $K$, each of the $(n-2)K$ third-party turns in the first $K$ rounds contributes $1$. From then on the walk decreases, and the rest of the sum is minus the chronological value of the $2h$ later turns of $n$. Those in rounds $K+1,\dots,K+h$ are worth $n(h-s)+h+1$ with $s=1,\dots,h$, and those in the final run are worth $h,h-1,\dots,1$. Therefore
\[
\delta^h_{nj}=(n-1)K-2b-\Bigl(h^2+2h+(n+1)\tbinom h2\Bigr).
\]

\emph{Arcs $i\to j$ with $i,j<n$.} Again the first $K$ rounds are retained. The agents $i$ and $j$ alternate in order, and $n$ is last in rounds $K-1$ and $K$. Let $u$ be the position of $i$ in $S_K$. If $j$ precedes $i$ in round $K$, the turns of $i$ and $j$ in the first $K$ rounds contribute at most $1$, and the $n(K-1)+u-2K$ third-party turns before the turn of $i$ in round $K$ contribute $1$ each. If not, $j$ precedes $i$ in round $K-1$, where $i$ has position $n-u$, and the corresponding numbers are at most $0$ and $n(K-2)+n-u-2(K-1)$. All other third-party turns up to round $K$ contribute $0$. In both cases the total up to round $K$ is at most $(n-2)(K-1)+u-1$. The positions of $i$ in the last $h$ rounds alternate between $n-u$ and $u$. So her remaining turns are worth
\[
h(h+1)+n\tbinom{h+1}2-\sum_{t=K+1}^{T}u_i(t)=\frac{(n+2)h^2}2+h-\mathbf 1_{\{h\text{ odd}\}}\Bigl(\frac n2-u\Bigr).
\]
Since $u\le n-1$, we obtain $\delta^h_{ij}\le(n-2)K-\frac12(n+2)h^2-h$ for both parities.

\emph{Parameters.} Let $h=\lceil\gamma_n\sqrt T\,\rceil$. Since $2b\ge\frac{2T}n-2$,
\[
\delta^h_{nj}\le\frac{(n-2)(n+1)}n\,T+2-\frac{(n+3)h^2}2-\frac{(n+1)h}2\le0 ,
\]
because $\frac12(n+3)\gamma_n^2=(n-2)(n+1)/n$. Also $\frac12(n+2)\gamma_n^2>n-2$, which gives $\delta^h_{ij}\le0$. Finally $\gamma_n<\sqrt2$ and $n\ge3$ imply $T-h-b-2\ge\frac23T-\sqrt{2T}-3>0$ for $T\ge12$.

\emph{All lengths.} For large $m$ put $h_0=\lceil\gamma_n\sqrt{m/n}\,\rceil$, write $m-h_0=nT+r$ with $0\le r<n$ and take $h=h_0+r$. For fixed $n$ we have $h=O(\sqrt T)$, so $T-h\ge b+2$ for all large $m$. The bounds on the defects decrease as $h$ increases with $T$ fixed. Hence $h_G(m)\le h_{K_n}(m)\le\gamma_n\sqrt{m/n}+n$ for all large $m$.
\end{proof}

The constant $\gamma_n$ is best possible for words of this form, whatever permutations are used.

\begin{proposition}[Optimality of $\gamma_n$]\label{prop:onerun}
Let $n\ge3$ be fixed, let $z$ be an agent with a neighbour in $G$, and let $W$ consist of $T$ permutation rounds followed by $h$ turns of $z$. If $W$ is $h$-universal for $G$, then $h\ge\gamma_n\sqrt T-O(1)$.
\end{proposition}
\begin{proof}
We may assume that $h<\gamma_n\sqrt T$. Put $K=T-h$ and let $i$ be a neighbour of $z$. Let $t$ be the number of rounds in which $z$ precedes $i$, and let $b$ be the last of them, with $b=0$ if $t=0$.

The final run is removed on $i\to z$, so the walk returns to $0$ after every round. The turns of $i$ and $z$ contribute $t-(T-t)$, and, if $b>0$, each of the $(n-2)(b-1)$ third-party turns before round $b$ contributes $1$. For $b=0$ the third-party contribution is zero. In either case
\begin{equation}\label{eq:onerun}
0\ge\delta^h_{iz}\ge2t-T+(n-2)(b-1) .
\end{equation}
Since $t\le b$, this gives $t\le T/n+1$.

On $z\to i$ the last $h$ rounds are removed. Let $v$ be the last round up to $K$ in which $i$ precedes $z$, with $v=0$ if there is none. If $v<K$, then $z$ precedes $i$ in the rounds $v+1,\dots,K$, so $t\ge K-v$ and $b\ge K$. Then~\eqref{eq:onerun} gives $2(K-v)\le T-(n-2)(K-1)\le(n-2)(h+1)$, so $K-v=O(h+1)$ in all cases. The first $K$ rounds contribute at least $K-2t+(n-2)(v-1)$. From then on the walk does not increase, and the remaining turns contribute minus the chronological value of the last $2h$ turns of $z$. This value is at most
\[
\tbinom{h+1}2+\sum_{s=1}^h(h+ns)=\frac{(n+3)h^2}2+O(h).
\]
Therefore
\[
0\ge\delta^h_{zi}\ge\Bigl(n-1-\frac2n\Bigr)T-\frac{(n+3)h^2}2-O(h+1)
=\frac{n+3}2\bigl(\gamma_n^2T-h^2\bigr)-O(h+1),
\]
because $n-1-\frac2n=\frac{(n-2)(n+1)}n$. The claim follows.
\end{proof}

\begin{remark}[Rounds at the end with one deletion]\label{rem:lastrounds}
With one deletion, no beginning can pay for many rounds at the end. Suppose that $n\ge3$, that $\{i,j\}$ is an edge, and that a word ends with $T$ permutation rounds, where $(n-2)(T-2)\ge2n$. The last turns of $i$ and $j$ lie in the last round, so the pair budget in Corollary~\ref{cor:budget} is at most $2n-1$. Every third-party turn in the first $T-2$ of these rounds has charge at least one, since the next turn of $i$ or $j$ is not a last turn. There are at least $2n$ such turns, so the word is not universal. For $n\ge6$ five rounds suffice.
\end{remark}

\section{Local comparisons}\label{sec:local}
The preceding section varied the deletion budget to accommodate long drafts. We now keep just one deletion and vary which agents compare. The main question is how much longer a draft can be on a sparse connected graph than on $K_n$.

\subsection{An upper bound from the last turns}\label{sec:upper}
Throughout this subsection every component of $G$ has at least three vertices, and $W$ is universal for $G$. The bounds are immediate for the empty word, so take $m\ge1$. Put
\[
Q=\max_{\{i,j\}\in E(G)}(b_i+b_j),\qquad w=m-Q,\qquad O_{ij}=m-b_i-b_j ,
\]
so that $w=\min O_{ij}$ is the least number of items outside an edge. For a cut $s=m-\ell$ let $N_v=|X_v\cap(s,m]|$ count the picks of $v$ among the last $\ell$ turns. If $N_v\ge1$, then $d_v\ge s+N_v$, so
\begin{equation}\label{eq:last-value}
c(d_v)\le\ell+1-N_v .
\end{equation}
From now on let $\ell=\lfloor w/3\rfloor+1$, so that $O_{ij}\ge w\ge3\ell-3$ for every edge. Call $v$ \emph{busy} if $N_v\ge2$.

If two neighbours both pick twice in this interval, each earlier third-party turn costs at least one unit of their pair budget (Corollary~\ref{cor:budget}). The budget is too small to pay for all of them. Thus the busy agents form an independent set. Proposition~\ref{prop:final} in Appendix~\ref{app:final} also shows that at most one agent picks three or more times in the interval. We can now count its turns.

\begin{theorem}[The outside count]\label{thm:outside}
Let every component of $G$ have at least three vertices, and let $W$ be universal for $G$. Then
\[
m\le3n+3\alpha(G)+Q-1+3X,
\]
where $X=0$ unless some agent $e$ picks $N_e\ge4$ times among the last $\ell$ turns, in which case $X=N_e-3$ and $b_e\ge2\ell+8$. In particular $X=0$ if $5Q\le2m+28$ or if $G$ has no leaves.
\end{theorem}
\begin{proof}
Let $B$ be the set of busy agents; $|B|\le\alpha(G)$ by Proposition~\ref{prop:final}(i). If nobody picks three times in the final interval, then $\ell=\sum_vN_v\le n+|B|$. Otherwise there is exactly one such agent $e$ (Proposition~\ref{prop:final}(iii)); its neighbour $z$ has $N_z=0$ and is not busy, so $\ell\le(n-|B|-1)+2(|B|-1)+N_e=n+|B|+N_e-3$. In both cases $w<3\ell\le3(n+\alpha(G)+X)$, and $m=w+Q$. If $N_e\ge4$, then $2\ell+8\le b_e\le Q-1$, since $z$ owns an item, and $\ell\ge(m-Q+1)/3$; together these give $5Q\ge2m+29$. Finally, agents with $N_e\ge3$ are leaves.
\end{proof}

It remains to show that $Q$ is small. Here we use the common chronological ranking.

\begin{lemma}[The heaviest edge]\label{lem:heaviest}
Let $G$ be connected, let $W$ be universal for $G$, and suppose $m+1\le n(n-1)$. Then
\[
\max_v F_v\le m\sqrt{m+1},\qquad Q<2(m+1)^{3/4}.
\]
\end{lemma}
\begin{proof}
For $m=0$ both bounds are immediate. For $m>0$ the common chronological ranking gives $F_b-F_a\le c(d_b)\le m$ on any arc $a\to b$ with $X_b\ne\varnothing$. If $X_b=\varnothing$, then $F_b-F_a\le0$. Thus $|F_a-F_b|\le m$ on every edge. Let $z$ maximise $F$ and list the vertices as $v_0=z,v_1,\dots,v_{n-1}$ in order of distance from $z$; then $v_k$ has distance at most $k$, and $F_{v_k}\ge F_z-km$. Since the values $F$ add up to $m(m+1)/2$,
\[
\frac{m(m+1)}2\ge\sum_{k=0}^{n-1}(F_z-km)^+ .
\]
If $F_z>(n-1)m$, the right side equals $nF_z-mn(n-1)/2>mn(n-1)/2$, contradicting $m+1\le n(n-1)$. Otherwise the right side is at least $\int_0^{F_z/m}(F_z-xm)\,dx=F_z^2/(2m)$, so $F_z\le m\sqrt{m+1}$. The $q=b_i+b_j$ items of an edge have distinct chronological values, so $q(q+1)/2\le F_i+F_j\le2F_z\le2m\sqrt{m+1}$, and $q<2(m+1)^{3/4}$.
\end{proof}

\begin{theorem}[Connected graphs]\label{thm:connected}
Every connected graph $G$ on $n\ge200$ vertices satisfies $\max\sigma(G)<3n+3\alpha(G)+30\sqrt n$.
\end{theorem}
\begin{proof}
Write $B=3n+3\alpha(G)$ and let $W$ be universal of length $m$. For $m<600$ the result follows from $B\ge3n$. Otherwise Theorem~5.4 of \citet{AnholcerEtAlDrafts} gives $m<17n+153\alpha(G)\le170n-153$, so $m+1\le n(n-1)$. By Lemma~\ref{lem:heaviest},
\[
5Q<10(m+1)^{3/4}\le2m+28
\]
(the last inequality holds at $600$ and the right side increases faster). Thus Theorem~\ref{thm:outside} gives $X=0$, so $m\le B+Q-1$ and every vertex picks at most three times in the last $\ell$ turns.

Now use the bound on $F_v$ a second time. Each earlier pick contributes at least $\ell+1$ to $F_v$, so $(b_v-3)(\ell+1)\le F_v$. Summing over the endpoints of a heaviest edge gives
\[
 Q\le6+\frac{2m\sqrt{m+1}}{\ell+1}<9+10\sqrt{m+1}.
\]
Indeed $\ell+1>(m-Q)/3+1>m/5-1$, and $50\sqrt{m+1}/(m-5)<3$ for $m\ge600$. Hence $m<B+8+10\sqrt{m+1}$. Completing the square gives
\[
(\sqrt{m+1}-5)^2<B+34,\qquad
m<B+58+10\sqrt{B+34}<B+30\sqrt n,
\]
since $B+34\le25n/4$ and $58<5\sqrt n$.
\end{proof}

For a bipartite graph, in particular a forest, K\H{o}nig's theorem \citep{Konig1931} gives $\alpha(G)+\nu(G)=n$, where $\nu(G)$ is the matching number.

\begin{corollary}[Paths, cycles and trees]\label{cor:families}
For $n\ge200$,
\begin{enumerate}
\item $\max\sigma(P_n)<\frac92n+\frac32+30\sqrt n$ and $\max\sigma(C_n)<\frac92n+30\sqrt n$,
\item every tree $T$ whose maximum matching misses $u$ vertices has $\max\sigma(T)<\frac92n+\frac32u+30\sqrt n$.
\end{enumerate}
\end{corollary}
\begin{proof}
Use $\alpha(P_n)=\lceil n/2\rceil$, $\alpha(C_n)=\lfloor n/2\rfloor$ and $\alpha(T)=n-\nu(T)=(n+u)/2$.
\end{proof}
For the star, with $\alpha=n-1$ and $u=n-2$, the bound is $6n+O(\sqrt n)$. Its exact maximum for $n\ge55$ is $4n-1$ (Theorem~\ref{thm:starspectrum}).

When every two vertices are close, the bundle sizes are nearly equal and the error is bounded.

\begin{proposition}[Diameter two]\label{prop:diameter}
Let $G$ have diameter two and $n\ge7$ vertices, and let $W$ be universal for $G$ with $m\ge3n$. Then $Q\le\bigl(2+\frac{12}{n-2}\bigr)\frac mn+4$. Consequently $\max\sigma(G)\le3n+3\alpha(G)+O(1)$ on graphs of diameter two.
\end{proposition}
\begin{proof}
By the count gap in Section~\ref{sec:tools}, if a neighbour of a vertex with $b$ items has $b+d+1$ items and $d\ge1$, then $dm\le b^2+2bd+\binom d2$. The smallest bundle size $p$ is positive, since an empty bundle would force its neighbours to have at most one item and all other vertices at most two. As $m\ge(n-2)p+2b+d+1$, the count gap gives
\begin{equation}\label{eq:distance}
 d(n-2)p<b^2 .
\end{equation}
Thus a neighbour of a vertex of size $p$ has at most $p+1+\frac p{n-2}$ items. Applying~\eqref{eq:distance} once more, every bundle has size at most
\[
p+2+\Bigl(1+\bigl(2+\tfrac1{n-2}\bigr)^2\Bigr)\frac p{n-2}\le p+2+\frac{6p}{n-2},
\]
and $p\le m/n$ gives the bound on $Q$. By Theorem~5.4 of \citet{AnholcerEtAlDrafts} we have $m=O(n)$, so $Q=O(1)$ and $5Q\le2m+28$ for large $n$. Theorem~\ref{thm:outside} gives the last claim.
\end{proof}

\subsection{First in, last out on paths and cycles}\label{sec:paths}

Why give neighbouring agents different numbers of items? In the range we need, equality is impossible.

\begin{proposition}[Equal bundles]\label{prop:equal}
Let $G$ have $n\ge5$ vertices and no isolated vertex, and let $3\le k\le n-1$. No universal word for $G$ gives exactly $k$ items to every agent.
\end{proposition}
\begin{proof}
Let $i$ be the agent whose $(k-1)$-st pick is the latest, and $j$ a neighbour. By that time everybody has picked $k-1$ times, so $p_i(k-1)\ge n(k-1)$ and $p_i(k)\ge n(k-1)+1$, while $p_j(k-1)<p_i(k-1)$. The late-pick witness $(W_{k-1})$ (Section~\ref{sec:tools}) gives
\[
\delta_{ij}\ge p_i(k-1)+p_i(k)-(m+1)-(k-1)^2\ge n(k-2)-(k-1)^2=(n-k)(k-2)-1>0 .\qedhere
\]
\end{proof}

For the path we alternate bundle sizes along the chain. When the turns of two neighbours interlace, one inequality settles both comparisons.

\begin{corollary}[Interlaced edges]\label{cor:interlaced}
Let $\{i,j\}$ be an edge, $q_1<\dots<q_a$ the turns of $j$ and $p_1<\dots<p_b$ those of $i$, where $a\ge2$, $b\in\{a,a+1\}$ and
\[
q_1<p_1<q_2<p_2<\dots<q_a<p_a .
\]
Call $j$ the \emph{leader} and $i$ the \emph{follower}. Put $p_{a+1}=m+1$ if $b=a$. Then $\delta_{ji}<0$ and $\delta_{ij}=p_{a-1}+p_a+p_{a+1}-(2m+a+1)$. Thus both defects are nonpositive if and only if $i$ satisfies the \emph{turn-sum condition}
\begin{equation}\label{eq:turn-sum}
p_{a-1}\le c(p_a)+c(p_{a+1})+a-1 .
\end{equation}
\end{corollary}
\begin{proof}
For $j\to i$ apply Lemma~\ref{lem:matching}(b) with $r=b-1$. For $i\to j$ part (a) with $r=a-1$ gives
\[
\delta_{ij}\le m-a+2-\sum_{s=a-1}^{b}c(p_s)
=p_{a-1}+p_a+p_{a+1}-(2m+a+1).
\]
To attain the bound start from the chronological ranking of agent $i$. Move item $q_1$ to the top and, for $1\le s\le a-2$, place $q_{s+1}$ immediately below $p_s$. Each move crosses only third-party items, by interlacing. All own scores are unchanged and the moves preserve sincere picking by Lemma~2.2 of \citet{AnholcerEtAlDrafts}. The least valuable target is $q_a$, the first is worth $m$, and each other survivor is worth exactly one less than its match. This gives equality.
\end{proof}

\parhead{The path construction.} The path starts with an \emph{opening} of $13$ vertices and continues with a \emph{chain}:
\[
e_1,\,o_1,\,e_2,\,o_2,\,\dots,\,o_6,\,e_7,\qquad z_1,\,y_1,\,z_2,\,y_2,\,\dots,
\]
where the chain ends with $z_K$ or with $y_K$ for some $K\ge1$. The agents $o_k$ receive three items, $e_k$ and $y_j$ four, and $z_j$ five; we put $y_0=e_7$. The word is
\[
W=A\ B\ o_6^3\,e_7^3\ G_1G_2\cdots G_K\ [\,y_K^4\,]\ H_KH_{K-1}\cdots H_1\ T,
\]
where the turn $y_K^4$ is present only if the chain ends with $y_K$, turns of agents that do not exist are left out, and
\begin{align*}
A&=o_1^1\,e_1^1\ \prod_{k=1}^{5}\bigl(o_{k+1}^1\,e_{k+1}^1\,o_k^2\,e_k^2\bigr),\\
B&=e_7^1\,y_1^1\,z_1^1\,o_6^2\,e_6^2\,e_7^2\,y_2^1\,z_2^1\,y_1^2\,z_1^2,\\
G_j&=y_{j+2}^1\,z_{j+2}^1\,y_{j+1}^2\,z_{j+1}^2\,y_j^3\,z_j^3,\qquad H_j=y_{j-1}^4\,z_j^4\,z_j^5 .
\end{align*}
The \emph{tail} $T$ consists of the last $17$ turns. Read from the end of the word, they are
\[
e_1^4,\ e_2^4,\ e_1^3,\ e_3^4,\ e_4^4,\ e_2^3,\ o_1^3,\ e_3^3,\ o_2^3,\ e_5^4,\ e_4^3,\ o_3^3,\ e_5^3,\ o_4^3,\ e_6^4,\ e_6^3,\ o_5^3 .
\]

The first two picks move along the opening in $A$ and $B$. The blocks $G_1,\dots,G_K$ advance along the chain, and $H_K,\dots,H_1$ complete it in reverse order. The tail completes the opening according to the turn sums. Figure~\ref{fig:wave} shows the word for the chain $z_1,y_1,z_2$.

\begin{theorem}[Paths]\label{thm:paths}
For every $n\ge14$ this word is universal for $P_n$ and has $\lfloor\frac92n\rfloor-12$ turns. Hence
\[
\bigl\lfloor\tfrac92n\bigr\rfloor-12\ \le\ \max\sigma(P_n)\ <\ \tfrac92n+\tfrac32+30\sqrt n\qquad(n\ge200).
\]
\end{theorem}
\begin{proof}
The opening has $6\cdot3+7\cdot4=46$ items. A chain ending with $z_K$ adds $2K-1$ vertices and $9K-4$ items, and one ending with $y_K$ adds $2K$ vertices and $9K$ items. This gives the stated length in both parities. Corollary~\ref{cor:families} gives the upper bound. To prove universality we check interlacing and the turn sums.

\emph{Interlacing.} For $k\le6$ the first two turns of $o_k$ alternate with those of each of $e_k,e_{k+1}$ in $A$ and $B$, starting with $o_k$. For $k\le5$ the tail places $o_k^3$ before both corresponding third turns, and $o_6^3$ precedes $e_7^3$ and the tail. So $o_k$ leads both its neighbours.

On the chain, $y_{j-1}$ and, when present, $y_j$ lead $z_j$. Up to the third turn, each turn of $z_j$ follows the corresponding turns of its leaders and precedes their next turns, by $B$, $e_7^3$ and the blocks $G_j$. The fourth turn of $y_{j-1}$ opens $H_j$, and that of $y_j$ lies in $H_{j+1}$ or is the separate turn $y_K^4$, before $H_j$. Thus both fourth turns lie between $z_j^3$ and $z_j^4$.

\emph{Turn sums.} By Corollary~\ref{cor:interlaced} it remains to check~\eqref{eq:turn-sum} for every follower. The tail gives $c(e_k^3)+c(e_k^4)=4,8,12,16,23,31$ for $k=1,\dots,6$.
\begin{itemize}
\item The second turn of $e_k$ is $4k+2$ for $k\le5$ and at most $27$ for $k=6$. This is at most $c(e_k^3)+c(e_k^4)+2$, with equality for $k\le4$.
\item The second turn of $e_7$ is at most $28$, while $e_7^3$ and $e_7^4$ precede $z_1^4$, $z_1^5$ and the tail. So the right side of~\eqref{eq:turn-sum} is at least $20+21+2$.
\item For $z_j$ we have $a=4$. The turn $z_j^3$ ends $G_j$, so $z_j^3\le34+6j$. After $z_j^5$ come $H_{j-1},\dots,H_1$ and the tail, so $c(z_j^5)=15+3j$ and $c(z_j^4)=16+3j$. The right side of~\eqref{eq:turn-sum} is exactly $34+6j$.\qedhere
\end{itemize}
\end{proof}

\parhead{Closing the cycle.} The two ends of the path in Figure~\ref{fig:wave} can ignore each other. On a cycle both ends of the chain have to meet an agent with three items. We bring one pick from the far end of the chain to turn $2$, reserve two more early picks for that end and rearrange the tail.

\begin{theorem}[Cycles]\label{thm:cycles}
For every $n\ge32$ the spectrum $\sigma(C_n)$ contains $\lfloor\frac92n\rfloor-24-(n\bmod2)$. Hence $\max\sigma(C_n)=\frac92n+O(\sqrt n)$.
\end{theorem}
\begin{proof}
The upper bound is Corollary~\ref{cor:families}. For the lower bound put $p=11$, $\varepsilon=n\bmod2$ and $K=(n-2p-2-\varepsilon)/2\ge4$. Going around the cycle, name the agents
\[
o_0,\,e_1,\,o_1,\,\dots,\,e_p,\,o_p,\ [x],\ y_0,\,z_1,\,y_1,\,\dots,\,z_K,\,y_K .
\]
Brackets mark an agent or a turn that is present only if $\varepsilon=1$. The agents $o_k$ and $x$ receive three items, $e_k$ and $y_j$ four, and $z_j$ five. The length is $m=7p+7+9K+3\varepsilon=\lfloor\frac92n\rfloor-24-\varepsilon$. The word is
\[
W=A\ B\ G_1\cdots G_K\ y_K^4\ H_K\cdots H_1\ T,\qquad H_j=y_{j-1}^4\,z_j^4\,z_j^5,
\]
where
\begin{align*}
A&=o_0^1\,y_K^1\,o_1^1\,e_1^1\,o_0^2\ \prod_{k=1}^{p-1}\bigl(o_{k+1}^1\,e_{k+1}^1\,o_k^2\,e_k^2\bigr)\ [x^1]\,y_0^1\,o_p^2\,e_p^2\,[x^2],\\
B&=y_1^1\,z_1^1\,y_0^2\,y_{K-1}^1\,z_K^1\,y_K^2\,o_0^3\,o_p^3\,[x^3]\ y_2^1\,z_2^1\,y_1^2\,z_1^2\,y_0^3,\\
G_j&=y_{j+2}^1\,z_{j+2}^1\,y_{j+1}^2\,z_{j+1}^2\,y_j^3\,z_j^3 .
\end{align*}
In $G_j$ we omit turns that already occur in $A$ or $B$ and turns that do not exist. The tail $T$ contains the third and fourth turns of $e_1,\dots,e_p$ and the third turns of $o_1,\dots,o_{p-1}$. Their chronological values are the numbers $1,\dots,32$, distributed as follows.
\[
\setlength{\arraycolsep}{4.5pt}
\begin{array}{c|ccccccccccc}
k&1&2&3&4&5&6&7&8&9&10&11\\\hline
c(e_k^4)&2&5&4&9&1&3&15&17&19&14&23\\
c(e_k^3)&6&7&11&10&22&24&16&18&21&30&26\\
c(o_k^3)&8&12&13&25&28&27&20&29&32&31&
\end{array}
\]

\emph{Interlacing.} In $A$ the first two turns of $o_{k-1}$ and of $o_k$ alternate with those of $e_k$, starting with the leader. The turns $o_0^3,o_p^3$ lie in $B$, and in the tail each $o_k^3$ precedes $e_k^3$ and $e_{k+1}^3$. So both neighbours lead $e_k$. At the joins $o_0$ leads $y_K$. If $x$ is absent, $o_p$ leads $y_0$. Otherwise $o_p$ leads $x$ and $x$ leads $y_0$. Both $y_{j-1}$ and $y_j$ lead $z_j$. Their first turns precede $z_j^1$, their second turns lie between $z_j^1$ and $z_j^2$, and their third turns between $z_j^2$ and $z_j^3$, by $A$, $B$ and the order inside the blocks $G_{j-2},G_{j-1},G_j$. Their fourth turns lie between $z_j^3$ and $z_j^4$ because the blocks $H$ are in decreasing order.

\emph{Turn sums.} By Corollary~\ref{cor:interlaced} it remains to check~\eqref{eq:turn-sum} for every follower.
\begin{itemize}
\item The second turn of $e_k$ is $4k+5$ if $k<p$ and $4p+4+\varepsilon$ if $k=p$. The table gives $c(e_k^3)+c(e_k^4)+2=10,14,17,21,25,29,33,37,42,46,51$ for $k=1,\dots,11$, which suffices.
\item The second turns of $y_0$ and $y_K$ are at most $4p+10+2\varepsilon$, and their last two turns precede the tail. So the right side of~\eqref{eq:turn-sum} exceeds $6p$.
\item If $x$ is present, then $x^2=4p+6$ and $x^3=4p+15$. Here $a=b=3$ and~\eqref{eq:turn-sum} reads $x^2+x^3\le m+3$, which holds as $K\ge4$.
\item For $z_j$ we have $a=4$. The words $A$ and $B$ have $4p+17+3\varepsilon$ turns together and each $G_i$ has at most six, so $z_j^3\le4p+17+3\varepsilon+6j$. After $z_j^5$ come $H_{j-1},\dots,H_1$ and $T$, so $c(z_j^5)=3p+3j-3$ and $c(z_j^4)=3p+3j-2$. The right side of~\eqref{eq:turn-sum} is $6p+6j-2$, and $2p\ge19+3\varepsilon$.\qedhere
\end{itemize}
\end{proof}

\subsection{Stars}\label{sec:stars}
Let the star have centre $c$ and $n-1$ leaves. The centre picks at $c_1<c_2<\cdots$, a leaf $\ell$ at $\ell_1<\ell_2<\cdots$, and a leaf with $q$ items is a \emph{$q$-leaf}. Let $d_n$ be the least integer $d$ for which some integer $a\ge0$ satisfies
\begin{equation}\label{eq:dn}
2a\ge n-2-3d\qquad\text{and}\qquad3a\le d-1 .
\end{equation}

\begin{theorem}[The spectrum of a star]\label{thm:starspectrum}
For every $n\ge55$,
\[
\sigma(K_{1,n-1})=\{0,\dots,3n-1\}\cup\{3n+d_n,\dots,4n-1\}.
\]
\end{theorem}

Appendix~\ref{app:stars} shows that $\frac{3n-4}{11}\le d_n\le\frac{3n+8}{11}$, so the second interval starts at $\frac{36}{11}n+O(1)$. For instance, $d_{60}=16$, and a star with $60$ vertices admits exactly the lengths $0,\dots,179$ and $196,\dots,239$.

Both inequalities in~\eqref{eq:dn} come from the following words, in which $a$ leaves have two items and $t=a+d$ leaves have four.

\begin{proposition}\label{thm:stars}
Let $a\ge0$ and $t\ge4a+1$, and suppose that $s=n-1-a-t$ satisfies $0\le s\le2t+1-2a$. List $s$ leaves as $S$, $a$ leaves as $A$ and the other $t$ leaves as $I_0$. Let $I_1,I_2,I_3$ be permutations of $I_0$ in which the three positions of every leaf add up to at most $\lceil3(t+1)/2\rceil$, as in the proof of Proposition~4.3 of \citet{AnholcerEtAlDrafts}. Then the word
\[
S,\ A,\ c,\ S,\ A,\ I_0,\ c,\ c,\ I_1,\ I_2,\ I_3,\ \overline S
\]
is universal for the star and has length $3n+t-a$.
\end{proposition}
\begin{proof}
The centre picks at $c_1=s+a+1$, $P$ and $P+1$, where
\[
 P=2s+2a+t+2,\qquad m=P+1+3t+s,\qquad
 c(P)+c(P+1)=2m+1-2P .
\]

\emph{Leaves with four items.} Each leaf of $I_0$ picks once between $c_1$ and $P$, then at $g_r=P+1+(r-1)t+u_r$ for $1\le r\le3$, where $u_r$ is its position in $I_r$. Each turn of the centre precedes the corresponding turn of the leaf, so the centre is protected by Lemma~\ref{lem:matching}(b). In the other direction the leaf's first turn precedes $P$, and part (a) of that lemma bounds its defect by
\[
m-1-\sum_{r=1}^3c(g_r)
 =g_1+g_2+g_3-2m-4
 =2a-2t-1+u_1+u_2+u_3\le0 .
\]
Here $u_1+u_2+u_3\le\lceil3(t+1)/2\rceil\le2t+1-2a$ because $t\ge4a+1$.

\emph{Leaves with two or three items.} Each such leaf picks before $c_1$ and again before $P$, so Lemma~\ref{lem:matching}(b) protects the leaf. For the centre, $2P-m-2=s+2a-2t-1\le0$ gives $c(P)+c(P+1)\ge m-1$. Thus its three picks are worth at least $m$, enough against a pair. Against a triple at least one survivor follows $c_1$ and is worth at least one point less than the first pick of the centre. The other survivor is worth at most $m$, which proves EFX.
\end{proof}

\begin{proof}[Attainable lengths in Theorem~\ref{thm:starspectrum}]
The lengths up to $2n$ are covered by Propositions~4.1 and~4.2 of \citet{AnholcerEtAlDrafts}. Proposition~4.3 there gives $2n+t$ for $1\le t\le n-1$, since $t$ leaves have only one neighbour.

Let $m=3n+d$ with $d_n\le d\le n-1$, and let $a\ge0$ be the least integer with $2a\ge n-2-3d$. A solution of~\eqref{eq:dn} for $d_n$ is also one for $d$, so $3a\le d-1$. Put $t=a+d$ and $s=n-1-a-t$. Then $t\ge4a+1$ and $s+2a=n-1-d\le2t+1$. If $a=0$, then $s=n-1-d\ge0$. Otherwise $2a\le n-1-3d$ and $s\ge2d$. So Proposition~\ref{thm:stars} applies.
\end{proof}

\parhead{Why there is a gap.} For $n\ge55$ and $m\ge3n$ the centre receives exactly three items. If it received four or five, the positions after its penultimate turn would exceed the total allowed by Lemma~\ref{lem:lateturns}, and Theorem~\ref{thm:outside} and the count gap rule out more. Now let $m=3n+d$. Set aside the final picks of the $3$-leaves that have already picked twice before $c_2$. Their total position is largest when they occupy the very last slots. Keeping track of the difference from this maximum forces both inequalities~\eqref{eq:dn} on the number $a$ of $2$-leaves. Thus $d\ge d_n$. Appendix~\ref{app:stars} proves both this exclusion and the upper bound $m\le4n-1$.

\subsection{Dropping a few comparisons}\label{sec:small}

With $n\ge5$ agents and all pairs comparing, no universal word has more than $2n$ items \citep[Theorem~7.5]{AnholcerEtAlDrafts}. How many comparisons must be dropped to admit one more?

\begin{theorem}[Beyond $2n$ items]\label{thm:drop}
Let $n\ge5$ and let $G$ be a graph on $n$ vertices with $2n+1\in\sigma(G)$. Then $G$ misses at least $\lceil n/2\rceil-2$ of the edges of $K_n$. Equality holds exactly when $G$ is obtained from $K_n$ by deleting $\lceil n/2\rceil-2$ edges at one vertex. In this case one agent receives three items and all others receive two. Every missing edge is incident with the owner of the triple.
\end{theorem}
\begin{proof}
After deleting $\lceil n/2\rceil-2$ edges at a vertex $x$, its degree is $\lfloor n/2\rfloor+1$. Proposition~4.3 of \citet{AnholcerEtAlDrafts} with $I=\{x\}$ gives $2n+1\in\sigma(G)$.

Conversely, let $W$ be universal for $G$ of length $m=2n+1$, and let $e$ be the number of missing edges. It suffices to treat $e\le\lceil n/2\rceil-2$, equivalently $2e\le n-3$. So every degree is at least $n-1-e\ge(n+1)/2\ge3$, and a vertex outside a set of at least $(n+1)/2$ vertices has a neighbour in it. We use the count gap and the late-pick witnesses of Section~\ref{sec:tools} and Lemma~\ref{lem:dominance}.

\emph{Sizes.} By the count gap, a vertex with $p\le2$ items has no neighbour with $p+2$ or more. If some agent had at least four items, all her neighbours would have at least three. These are at least $(n+3)/2$ vertices, and an agent with at most one item would be adjacent to one of them. Hence all agents would have at least two items, and $m>2n+1$. So nobody has more than three items. Let $A$ be the set of agents with at most one item and $B$ the set of triple owners. No edge joins $A$ to $B$, and counting items gives $|B|=1+\sum_{i\in A}(2-b_i)\ge1+|A|$.

\emph{The latest triple owner.} Let $x\in B$ have the latest second pick, and let $t_1<t_2<t_3$ be her turns. By $(W_2)$ a neighbour of $x$ who owns a pair takes her second item before $t_2$ or by turn~$4$. If a pair finished later than $t_2$, we would have $t_2<4$. All neighbouring triples would already have picked twice by $t_2$, and every neighbouring pair by turn~$4$. This is impossible with at least three neighbours. So every neighbour picks twice before $t_2$, and $t_2\ge2\deg(x)+2\ge n+3$. If one of them owned a triple, $(W_2)$ would give $t_2+t_3\le m+5=2n+6$, which is too small. Thus the set $N$ of neighbours of $x$ consists of pair owners. By Lemma~\ref{lem:dominance}, a neighbour who starts after $x$ starts by turn~$2$. If there were one, $x$ would start first and all its neighbours would have to start by turn~$2$. Hence all of $N$ start before $x$, and $(W_1)$ gives
\begin{equation}\label{eq:drop-sum}
t_1+t_2+t_3\le2m+3=4n+5 .
\end{equation}

\emph{Turns after $t_2$.} Let $r$ be the number of pair owners outside $N$. They, and all agents in $A$, have neighbours in $N$. By $(W_1)$ an agent of $A$ with one item starts before such a neighbour, hence before $t_1$. A pair owner $i\notin N$ either starts before such a neighbour, hence before $t_1$, or satisfies $p_i(1)+p_i(2)\le m+2=2n+3$. In both cases she has at most one pick after $t_2$. Let $\rho\le r$ be the number of pair owners with a pick after $t_2$, and $\tau\le|B|-1$ the number of triple owners other than $x$ with a pick after $t_2$. Then $m-t_2=1+\rho+\tau$, and~\eqref{eq:drop-sum} gives
\[
 t_1\le4n+4-2t_2=2\rho+2\tau+4 .
\]
The $\rho$ pair owners all start before $t_1$. In the second case above this holds because their first turns are at most $2n+3-(t_2+1)=\rho+\tau+2\le e+2$, whereas $t_1>|N|\ge n-1-e\ge e+2$. Hence $|N|+\rho+a_1\le t_1-1\le2\rho+2\tau+3$, where $a_1$ is the number of agents with exactly one item. Substituting $|N|=n-1-r-(|B|-1)-|A|$, $\rho\le r$ and $\tau\le|B|-1$, we obtain
\[
 n-4\ \le\ 2r+3(|B|-1)+a_0,
\]
where $a_0=|A|-a_1$ is the number of agents without items.

\emph{Missing edges.} The vertex $x$ misses $r+(|B|-1)+|A|$ edges, and there are $|A|(|B|-1)$ further missing edges between $A$ and $B$. If $A=\varnothing$, then $|B|=1$ and $n-4\le2r\le2e\le n-3$. So $e=r=\lceil n/2\rceil-2$, and all missing edges are at $x$. If $A\ne\varnothing$, then
\[
 2e-(n-4)\ \ge\ (2|A|-1)(|B|-1)+2|A|-a_0\ \ge\ 2,
\]
contrary to $2e\le n-3$.
\end{proof}

With four agents, twelve items become possible as soon as one comparison is dropped. In particular the restriction $n\ge5$ for equal triples in Proposition~\ref{prop:equal} is sharp.

\begin{proposition}[Three rounds on four vertices]\label{prop:small}
A graph on four vertices admits a universal word of length $12$ if and only if it is incomplete. In that case three permutation rounds suffice.
\end{proposition}
\begin{proof}
The complete graph is excluded by \citet[Theorem~7.5]{AnholcerEtAlDrafts}. For a missing edge $\{3,4\}$ use
\[
                        \mathtt{1234}\quad\mathtt{4321}\quad\mathtt{1243}.
\]
Each pair reverses order in the second round. Write $v_i$ for the position of $i$ in the third round, so $(v_1,v_2,v_3,v_4)=(1,2,4,3)$. In Lemma~\ref{lem:rounds} we have $A_{ij}=1$ and $K=2$. Thus $\delta_{ij}=v_i-i$ for $i<j$ and $\delta_{ij}=i+v_i-7$ for $i>j$. The only positive defect is on $3\to4$.
\end{proof}

\begin{proposition}[Gaps on the four- and five-cycles]\label{prop:c4}
On $C_4$ every length through $10$ works, $11$ fails and $12$ works again. On $C_5$ every length through $12$ works and $13$ fails.
\end{proposition}
\begin{proof}
By Propositions~4.1--4.3 of \citet{AnholcerEtAlDrafts}, both cycles admit all lengths through $n+2$ and from $2n-1$ through $2n+2$. For length $8$ on $C_5$ use $\mathtt{13452542}$ with vertices labelled cyclically. Both singletons pick before all pairs, and the only adjacent pair owners, $4$ and $5$, each have chronological floor $8$. Length $12$ on $C_4$ follows from Proposition~\ref{prop:small}.

Suppose that $W$ is universal of length $m=11$ on $C_4$ or $m=13$ on $C_5$. By the count gap, a vertex with $p\le2$ items has neighbours of size at most $p+1$. If $p\le1$, its neighbours have at most two items and the remaining vertices at most three, giving at most $8$ or $11$ items. If some vertex has at least four items, its neighbours have at least three and the remaining vertices at least two, giving at least $12$ or $14$. So $C_4$ has one pair and three triples, and $C_5$ has two pairs and three triples.

\emph{The latest second pick.} Consider a set of $s\ge4$ vertices, each with a neighbour in the set that owns a triple. The latest second pick $R$ in the set satisfies $R\ge2s$, and its owner $i$ has such a neighbour whose second turn precedes $R$. By $(W_2)$ a pair owner would have $R\le4$, and a triple owner has $2R+1\le R+p_i(3)\le m+5$.

On $C_4$ all four vertices qualify, giving $8\le R\le7$. If the two pairs on $C_5$ are adjacent, all five vertices qualify, giving $10\le R\le8$. Otherwise the sizes around $C_5$ are $2,3,2,3,3$. Omit the triple between the pairs. The other four vertices qualify, so $R=8$ and their first two picks fill the first eight turns. The omitted vertex gets at most $5+4+3=12$ chronologically. She can rank the first item of a neighbouring pair first, preserving her own scores and all picks. Removing the other item leaves her envying the pair owner.
\end{proof}

In particular $K_4$ with one edge removed, which contains a four-cycle, admits $12$ items but excludes $11$. The first version of this paper asked about length $13$ on $C_5$. That case was also settled by \citet{MaZhang2026}.

\section{Conclusion and open problems}\label{sec:open}
The two leading terms leave different questions open. For paths and cycles the issue is the error term. For long drafts it is the cost of insisting on a particular format.

\begin{problem}[The additive error]
Is $\max\sigma(P_n)=\frac92n+O(1)$, and does the same hold for cycles? Do paths also admit every length up to $\frac92n-O(1)$? By Theorem~\ref{thm:outside} it would suffice to bound the number of items on a heaviest edge of a long universal word, as we can do on graphs of diameter two (Proposition~\ref{prop:diameter}).
\end{problem}

\begin{problem}[Stars and general graphs]\label{prob:stars}
What is the least $n_0$ such that the two-interval formula in Theorem~\ref{thm:starspectrum} holds for every $n\ge n_0$? Which families of connected graphs attain $3n+3\alpha(G)+o(n)$?
\end{problem}

\begin{problem}[Budgets for arbitrary words]
For a fixed graph $G$ all of whose components have at least three vertices, does $h_G(m)/\sqrt{m/n}$ converge as $m\to\infty$, and to what limit? Theorem~\ref{thm:unequal} puts the limit superior strictly below the constant $c_n$ for permutation rounds. In particular, on $K_3$ can splitting the extra turns among several agents improve on $\gamma_3=2/3$?
\end{problem}

\begin{problem}[Complexity]
Given $G$ and $m$, deciding whether $m\in\sigma(G)$ is NP-complete, even on graphs of diameter two \citep[Theorem~6.4]{AnholcerEtAlDrafts}. Can it be decided in polynomial time on paths or trees? A given word is easy to verify (Remark~\ref{prop:verify}), but we do not know how to search the space of words efficiently, even for paths.
\end{problem}

\noindent\textbf{AI disclosure.} The authors used generative AI to help organise the manuscript, edit its exposition and check how the mathematical arguments depend on one another. The authors are responsible for the statements, proofs and references in the submitted article.

\begin{appendices}
\section{Counting the last turns}\label{app:final}
For an edge $\{i,j\}$ let $O_{ij}=m-b_i-b_j$ and put $w=\min_{\{i,j\}\in E(G)}O_{ij}$. We first bound the length for an arbitrary positive deletion budget, as needed in Theorem~\ref{thm:budget}. We then sharpen the count for a single deletion to prove the estimate used in Theorem~\ref{thm:outside}.

\subsection{An arbitrary deletion budget}\label{app:budget}

\begin{proposition}[A bound for arbitrary words]\label{prop:linear-h}
Let $h\ge1$, let every component of $G$ have at least three vertices, and let $W$ be $h$-universal for $G$ with $m\ge72h+24$. Then
\[
m<6(2h+1)\bigl(hn+11h\,\alpha(G)+1\bigr).
\]
\end{proposition}
\begin{proof}
\emph{Items outside an edge.} We first show that $w>m/6$. By Theorem~\ref{thm:exact}, $|F_a-F_b|\le hm$ on every edge. Let $\{i,j\}$ be an edge with $q=b_i+b_j$ items, put $X=(F_i+F_j)/2$, and let $k$ be a third vertex adjacent to $i$ or $j$. Then $F_k\ge X-\frac32hm$, so $m(m+1)/2\ge F_i+F_j+F_k\ge3X-\frac32hm$, while $2X\ge q(q+1)/2$. Hence $q^2<\frac23m^2+(\frac23+2h)m\le\frac{25}{36}m^2$, because $m\ge72h+24$.

\emph{Independence of busy agents.} We may assume $w\ge2h+1$, since otherwise $m<6w\le12h+6$. Let $\ell=\lfloor w/(2h+1)\rfloor$, let $N_v$ count the picks of $v$ among the last $\ell$ turns, and call $v$ busy if $N_v\ge h+1$. Busy agents are independent: if $i,j$ were adjacent and busy, every third-party turn before the last $\ell$ turns would have charge at least one by Corollary~\ref{cor:budget}(a), since the first turn of $i$ or $j$ after it is not among the last $h$ turns of its owner. There are at least $w-\ell+2h+2$ such turns, while the budget $c(D^h_i)+c(D^h_j)$ consists of $2h$ distinct values at most $\ell$. So $w-\ell+2h+2\le2h\ell$, contradicting $w\ge(2h+1)\ell$.

\emph{Picks of a busy agent.} Let $x$ be busy and $y$ a neighbour; then $N_y\le h$, and $X_y\ne\varnothing$ since $y$ would otherwise envy $x$. For a third-party turn $g\le s=m-\ell$, evaluating the walk of $y\to x$ at $m$ and that of $x\to y$ at $s$ gives
\[
\kappa(g)\ge\bigl(|X_x\cap(g,m]|-h-|X_y\cap(g,m]|\bigr)+\bigl(|X_y\cap(g,s]|-|D^h_y\cap(g,s]|-|X_x\cap(g,s]|\bigr)\ge N_x-2h ,
\]
because $D^h_y$ has at most $h-N_y$ turns up to $s$. There are at least $w-\ell$ such turns, and the budget is at most $h\ell+hm$. As $\ell\le w/3$ and $m<6w$, we get $(N_x-2h)\cdot\frac23w\le h(\frac13w+6w)$, so $N_x\le\frac{23}2h$.

\emph{Counting the interval.} Thus $\ell=\sum_vN_v\le hn+11h\,\alpha(G)$, and $w<(2h+1)(\ell+1)$. With $m<6w$ the claim follows.
\end{proof}

\subsection{One deletion}\label{app:one}
Assume now that $W$ is universal and every component of $G$ has at least three vertices. For a cut $s=m-\ell$, write $N_v$ for the number of turns of $v$ after $s$, as in Section~\ref{sec:upper}. We first consider an arbitrary cut.

\begin{lemma}[Terminal inequalities]\label{lem:terminal}
Let $\{i,j\}$ be an edge with $X_i,X_j\ne\varnothing$, and let $s=m-\ell$ be a cut.
\begin{enumerate}[label=\textup{(\alph*)}]
\item If $N_i\ge2$ and $N_j\ge2$, then $O_{ij}\le3\ell-6$.
\item If $N_i\ge3$ and $N_j=1$, then $O_{ij}\le3\ell-6$.
\item Let $N_i\ge3$ and $N_j=0$. Let $\rho_1$ be the number of third-party turns before $d_j$, let $a=|X_i\cap(d_j,s]|$, and let $E$ be the number of pairs $(g,p)$ of a third-party turn $g$ and a turn $p\in X_i$ with $d_j<g<p\le s$. Then
\[
(N_i-2)(O_{ij}-\ell+N_i)+a(\rho_1-1)+E\le2\ell+2-N_i ;
\]
in particular $O_{ij}\le3\ell-4$ if $\rho_1\ge1$.
\end{enumerate}
\end{lemma}
\begin{proof}
Up to turn $s$ agents $i$ and $j$ pick $b_i-N_i$ and $b_j-N_j$ times, so there are $\rho=O_{ij}-\ell+N_i+N_j$ third-party turns $g\le s$. We compare their charges with the budget $c(d_i)+c(d_j)$ of Corollary~\ref{cor:budget}.

(a) For $g\le s$, the first turn of $X_i\cup X_j$ after $g$ is not a last turn, since both agents pick at least twice after $s$; so $\kappa(g)\ge1$. By~\eqref{eq:last-value} the budget is at most $2\ell+2-N_i-N_j$, hence $O_{ij}\le3\ell+2-2(N_i+N_j)\le3\ell-6$.

(b) Now $d_j>s$, and the cut charge at $s$ gives $\kappa(g)\ge N_i-1-1-0=N_i-2\ge1$ for $g\le s$. The budget is at most $(\ell+1-N_i)+\ell$, so $O_{ij}-\ell+N_i+1\le2\ell+1-N_i$, that is, $O_{ij}\le3\ell-2N_i$.

(c) Now $d_j\le s$ and $\rho=O_{ij}-\ell+N_i$. Split the third-party turns $g\le s$ into the $\rho_1$ turns before $d_j$ and the $\rho_2=\rho-\rho_1$ turns in $(d_j,s]$. For $g<d_j$, the cut charge with the cut $d_j$ gives $\kappa(g)\ge(a+N_i)-0-1-1$. For $d_j<g\le s$, agent $j$ has no turn after $g$, and evaluating the walk of $j\to i$ at $y=m$ gives $\lambda_{ji}(g)\ge|X_i\cap(g,m]|-1=N_i-1+|X_i\cap(g,s]|$; summed over these turns this is $(N_i-1)\rho_2+E$. Finally $c(d_j)=1+a+\rho_2+\ell$, because after $d_j$ come the $a$ turns of $i$ and the $\rho_2$ third-party turns in $(d_j,s]$ and then the last $\ell$ turns. With~\eqref{eq:last-value} for $i$ we get
\[
(a+N_i-2)\rho_1+(N_i-1)\rho_2+E\le2\ell+2-N_i+a+\rho_2,
\]
which rearranges to the claim. If $\rho_1\ge1$, then $\rho\le(N_i-2)\rho\le2\ell+2-N_i$, that is, $O_{ij}\le3\ell+2-2N_i$.
\end{proof}

Now take $\ell=\lfloor w/3\rfloor+1$. Then $O_{ij}\ge3\ell-3$ on every edge. Recall that $v$ is busy if $N_v\ge2$.

\begin{proposition}[The final interval]\label{prop:final}
Let $m\ge1$.
\begin{enumerate}
\item The busy agents form an independent set.
\item If $N_i\ge3$, then $i$ is a leaf, its neighbour $z$ has $N_z=0$, every turn before $d_z$ belongs to $i$ or $z$, and
\[
(N_i-2)(2\ell+N_i-1)\le2\ell+b_i-2 ;
\]
in particular $b_i\ge2\ell+8$ if $N_i\ge4$. Moreover, with $a$ and $E$ as in Lemma~\ref{lem:terminal}\textup{(c)} for $j=z$, we have $a\ge1$ and $E\le a-1$.
\item At most one agent has $N_v\ge3$.
\end{enumerate}
\end{proposition}
\begin{proof}
A neighbour $j$ of a busy agent $i$ has $X_j\ne\varnothing$, since an empty observer violates EFX towards two items; so Lemma~\ref{lem:terminal} applies to every edge at $i$.

(i) If $i$ and $j$ were adjacent and busy, Lemma~\ref{lem:terminal}(a) would give $O_{ij}\le3\ell-6<w$.

(ii) Let $N_i\ge3$ and let $j$ be a neighbour. By (i) and Lemma~\ref{lem:terminal}(b), $N_j=0$, and Lemma~\ref{lem:terminal}(c) forces $\rho_1=0$: every turn before $d_j$ belongs to $i$ or $j$. If $i$ had two neighbours $j,k$ with $d_j<d_k$, the turn $d_j$ would precede $d_k$ and hence belong to $i$ or $k$, which is absurd. So $i$ is a leaf; call its neighbour $z$. With $\rho_1=0$ and $\rho=O_{iz}-\ell+N_i\ge2\ell-3+N_i$, Lemma~\ref{lem:terminal}(c) reads $(N_i-2)\rho+E\le2\ell+2-N_i+a$. Since $(N_i-2)\rho\ge\rho$, this gives $E\le a+5-2N_i\le a-1$, so $a\ge1$. Using instead $E\ge0$ and $a\le b_i-N_i$ we get $(N_i-2)(2\ell-3+N_i)\le2\ell+2+b_i-2N_i$, and adding $2(N_i-2)$ gives the displayed inequality. For $N_i\ge4$ it gives $2(2\ell+3)\le2\ell+b_i-2$.

(iii) Let $N_e,N_{e'}\ge3$ with $e\ne e'$, and let $z,z'$ be their neighbours. If $z\ne z'$, then $\{e,z\}\cap\{e',z'\}=\varnothing$ (otherwise $\{e,z\}$ would be a component with two vertices), and by (ii) the first turn of $z'$ comes after $d_z$, which is not before the first turn of $z$, which comes after $d_{z'}$, which is not before the first turn of $z'$; this is absurd. If $z=z'$, every turn before $d_z$ belongs to $z$, so all turns of $e$ and $e'$ before the cut lie in $(d_z,s]$, and $a_e=b_e-N_e$, $a_{e'}=b_{e'}-N_{e'}$. A turn of $e'$ is a third-party turn for the edge $\{e,z\}$ and vice versa, so each of the $a_ea_{e'}$ pairs of such turns is counted in $E_e$ or in $E_{e'}$. By (ii), $a_ea_{e'}\le a_e+a_{e'}-2$, that is, $(a_e-1)(a_{e'}-1)\le-1$, which is impossible.
\end{proof}

\section{The upper bound and the gap for stars}\label{app:stars}
We complete the proof of Theorem~\ref{thm:starspectrum}. Section~\ref{sec:stars} constructs words for the two stated intervals. Here we show that a universal word of length $m\ge3n$ has at most $4n-1$ turns and must reach the second interval.

We first locate the threshold $d_n$. A solution of~\eqref{eq:dn} satisfies $3(n-2-3d)\le6a\le2(d-1)$, so $11d_n\ge3n-4$. Conversely, write $d-1=3a+\rho$ with $0\le\rho\le2$. This $a$ satisfies~\eqref{eq:dn} if $11d\ge3n-4+2\rho$. When $11d\ge3n-2$, this can fail only for $\rho=2$ and $11d\in\{3n-2,3n-1\}$. But then $3$ divides $d$ and not $11d$, which is impossible. Hence
\begin{equation}\label{eq:dn-range}
11d\le3n-3\qquad\text{for every }d<d_n,
\end{equation}
and in particular $11d_n\le3n+8$.

\subsection{Why the centre receives three items}\label{app:centre}
Let $n\ge55$, let $W$ be universal of length $m\ge3n$, and let $k$ be the number of items of the centre. We use the count gap and the late-pick witness $(W_r)$ of Section~\ref{sec:tools}, and the following form of Lemma~6.1 of \citet{AnholcerEtAlDrafts}.

\begin{lemma}[Late turns]\label{lem:lateturns}
Let $1\le\tau\le k-1$ and suppose a $q$-leaf $\ell$ takes $a$ turns before $c_\tau$ in a universal word. Let $I$ count pairs $(i,j)$ with $i\le\tau$, $j\le a$ and $c_i<\ell_j$. Then
\[
\sum_{j>a}\ell_j
\le(q-\tau)(m+1)+a\tau+\binom{\tau+1}2-\binom{a+1}2-2I
\le(q-\tau)(m+1)+\tau^2 .
\]
\end{lemma}
\begin{proof}
Apply Lemma~6.1 of \citet{AnholcerEtAlDrafts} to $\ell\to c$ with the first $a$ own items and $T=\{c_1,\dots,c_\tau\}$. Substituting $\sum_{j>a}c(\ell_j)=(q-a)(m+1)-\sum_{j>a}\ell_j$ gives the first inequality. The difference between the two bounds is $(a-\tau)(a-\tau+1)/2+2I\ge0$.
\end{proof}

\begin{lemma}[The window]\label{lem:window}
Let $k\ge4$, let every leaf have $k-1$, $k$ or $k+1$ items, let $W$ be universal, and let $n>\frac{k(k-2)}{k-3}$. Then the latest $(k-1)$-st pick is the $(k-1)$-st turn of a $(k+1)$-leaf, and $2m\ge3(k-1)n+1-(k-1)^2$.
\end{lemma}
\begin{proof}
All agents have at least $k-1$ items, so the latest $(k-1)$-st pick $R$ satisfies $R\ge(k-1)n$, and $m\le(k+1)n-1$. If $R$ belongs to a $(k-1)$-leaf, $(W_{k-1})$ towards the centre gives $\delta\ge R-(k-1)^2>0$. If it belongs to a $k$-leaf, or to the centre while some leaf has at least $k$ items, $(W_{k-1})$ gives $\delta\ge2R-m-(k-1)^2\ge(k-3)n-k(k-2)>0$. If $R=c_{k-1}$ and all leaves have $k-1$ items, then $m=(k-1)n+1$, $c_{k-1}=m-1$ and $c_k=m$, and for the latest $(k-2)$-nd pick $R'\ge(k-2)n$ the witness $(W_{k-2})$ gives $\delta\ge2R'-m-(k-2)^2>0$ if $R'$ is a leaf's and $\delta\ge R'-3-(k-2)^2>0$ if $R'=c_{k-2}$. So $R=\ell_{k-1}$ for a $(k+1)$-leaf $\ell$, and $(W_{k-1})$ gives $3R+3\le\ell_{k-1}+\ell_k+\ell_{k+1}\le2(m+1)+(k-1)^2$.
\end{proof}

\begin{proof}[Proof that $k=3$]
Proposition~\ref{prop:diameter} gives $Q<3m/n+4$. Thus $5Q\le2m+28$, and Theorem~\ref{thm:outside} gives $m\le6n-4+Q<6n+3m/n$. It follows that $m<7n$, so the minimum bundle size is $p\le6$. The centre is at distance at most one from it, hence $k\le p+1+\frac p{n-2}<8$ by~\eqref{eq:distance}. Since $m\ge3n>63$, the count gap forces each leaf to have $k-1$, $k$ or $k+1$ items. If $k\le2$, then $m\le3(n-1)+2<3n$. If $k\in\{6,7\}$, Lemma~\ref{lem:window} gives $2m\ge15n-24>14n$. Both are impossible.

Now let $k\in\{4,5\}$. By Lemma~\ref{lem:window},
\begin{equation}\label{eq:range}
\tfrac{9n-8}2\le m\le5n-1\quad(k=4),\qquad 6n-7\le m\le6n-1\quad(k=5).
\end{equation}
Put $\gamma=c_{k-1}$ and $E=\sum_\ell(q_\ell-k+1)=m-(k-1)n-1=n_k+2n_{k+1}$, where $n_q$ is the number of $q$-leaves, and let $z$ be the number of $k$-leaves with all their turns before $\gamma$. The turns after $\gamma$ are $c_k$ and the late turns of the leaves, so Lemma~\ref{lem:lateturns} with $\tau=k-1$ gives
\begin{equation}\label{eq:sumk}
\tfrac12\bigl(m(m+1)-\gamma(\gamma+1)\bigr)\ \le\ m+(m+1)(E-z)+(k-1)^2(n-1).
\end{equation}
We claim $\gamma\le\Gamma:=(2k-1)n-m+z$. If $\gamma>(k-1)^2+1$, Lemma~\ref{lem:dominance} from the centre with $r=k-1$ gives at most $k-2$ turns before $\gamma$ for each $(k+1)$-leaf. Counting up to $\gamma$ gives $\gamma\le(k-1)n-n_{k+1}+z$, and $n_{k+1}\ge E-(n-1)=m-kn$. If $\gamma\le(k-1)^2+1$, the claim is immediate from $\Gamma\ge(k-2)n+1$.

With $D(z)=\Gamma(\Gamma+1)-m(m+1)+2m+2(m+1)(E-z)+2(k-1)^2(n-1)$, inequality~\eqref{eq:sumk} requires $D(z)\ge0$. But $D(z)-D(0)=z\bigl(z+2(2k-1)n-4m-1\bigr)\le0$ by~\eqref{eq:range}, as $z\le n-1$, and
\[
D(0)=\begin{cases}2(m-5n)^2-(n^2-19n+20)\le-\frac12(n^2-54n-24)<0, & k=4,\\[2pt] 2(m-\frac{13}2n)^2-\frac12(7n^2-66n+68)\le-3n^2+47n+64<0, & k=5,\end{cases}
\]
again by~\eqref{eq:range}. Hence $k=3$, every leaf has at most four items, and $m\le4n-1$.
\end{proof}

\subsection{Excluding the gap between the intervals}\label{app:gap}
\begin{proof}[Completion of the proof of Theorem~\ref{thm:starspectrum}]
Suppose that $W$ is universal of length $m=3n+d$ with $0\le d<d_n$, so $11d\le3n-3$ by~\eqref{eq:dn-range}. The centre has three items and every leaf has two, three or four. Write $a$ for the number of $2$-leaves. The number of $4$-leaves is $t=a+d$. If $t=0$, every agent has three items, which Proposition~\ref{prop:equal} excludes. So $t\ge1$.

\emph{The centre's second turn.} Put $\gamma=c_2$. Sum the positions after $\gamma$, using $c_3\le m$ and Lemma~\ref{lem:lateturns} with $\tau=2$ for the leaves. Since $\sum_\ell(q_\ell-2)=m-2n-1$, we obtain
\begin{equation}\label{eq:R}
\gamma(\gamma+1)\ge (m+1)(4n+2-m)-2m-8n+8
=3n^2-2nd-d^2-7n-d+10=:R .
\end{equation}
We claim that $\gamma>(6n+4-d)/4$. Since $17d+4\le5n$,
\begin{align*}
16R-(6n+4-d)(6n+8-d)
 &=12n^2-184n-d(20n+17d+4)+128\\
 &\ge n(12n-25d-184)+128>0,
\end{align*}
because $11(12n-25d-184)\ge57n-1949>0$. In particular $\gamma>7n/5$, and
\begin{equation}\label{eq:star-J}
 J:=m+2-2\gamma<\tfrac32d\le\tfrac32t .
\end{equation}

\emph{Counting late turns.} Call a turn early if it precedes $\gamma$, and late if it follows $\gamma$. By Lemma~\ref{lem:dominance} with $r=2$, each $4$-leaf has at most one early turn, since otherwise $\gamma\le5$. Both turns of every $2$-leaf are early, since a second turn after $\gamma$ would have position at most $4$.

Among the $3$-leaves let $u,v,w$ count those with exactly two, at most one, and all three turns early, respectively. Let $z$ count all leaves with no early turn. Counting vertices and then turns through $\gamma$ gives
\begin{equation}\label{eq:count}
 n=1+a+t+u+v+w,\qquad
 \gamma=2n-t-v-z+w.
\end{equation}
Set $e=c_3-\gamma-1$ and $r=d-3a-1$, and let $E$ be twice the number of $4$-leaves starting before $c_1$. If any such leaf exists then $c_1\le5$ by Lemma~\ref{lem:dominance} at the first pick. Thus $E\le\min\{2t,8\}$.

Lemma~\ref{lem:lateturns} bounds the sum of the late positions of a $4$-leaf by
\[
\begin{cases}
2m+4 &\text{if it starts between $c_1$ and $\gamma$,}\\
2m+6 &\text{if it starts before $c_1$,}\\
2m+5 &\text{if it has no early turn.}
\end{cases}
\]
In the first case $I=1$. Each of the $v$ leaves contributes at most $m+5$ to the sum of late positions.

Set aside the last turns of the $u$ leaves. Let $D$ be the sum of the $u$ largest positions in the word minus the sum of the positions set aside. Thus $D\ge0$. The remaining $L=3t+2v+z+1$ late positions sum to the first $L$ positions after $\gamma$ plus $D$. They comprise $c_3$ and the late turns of the $t$ and $v$ leaves. Hence
\begin{equation}\label{eq:star-late}
L\gamma+\binom{L+1}2+D\le\gamma+1+e+t(2m+4)+E+z+v(m+5).
\end{equation}
Here $z$ covers the extra unit for each $4$-leaf with no early turn. Substituting~\eqref{eq:count}, $m=3n+d$ and $t=a+d$, and collecting terms gives
\begin{equation}\label{eq:star-first}
0\le \frac{tr}2-3t(v+w)+vJ-2v^2
-z\left(\gamma+2v+\frac{z+1}2\right)+e+E-D .
\end{equation}
We will use the same estimate in a second form. Put
\[
 X=11d-3n+4\le1,\qquad
 A=\gamma-\tfrac32t+2v+\tfrac{z+1}2>0,
\]
where $A$ is positive because $t\le(n-1+d)/2<7n/11$ and $\gamma>7n/5$. Since $2r+3(J-2v-2z+2w)=X$, we obtain
\begin{equation}\label{eq:star-second}
0\le \tfrac t4X-\tfrac32tv-\tfrac92tw-2v^2-zA
       +\bigl(v-\tfrac34t\bigr)J+e+E-D .
\end{equation}

\emph{An early second pick on a $3$-leaf.} If $u+w=0$, then~\eqref{eq:count} gives $\gamma\le n+1+a\le(3n+1-d)/2$, since $2a+d=a+t\le n-1$. This contradicts the lower bound on $\gamma$. Thus $u+w\ge1$. Applying $(W_2)$ from the centre to one of these leaves gives $\gamma+c_3\le m+5$, or
\begin{equation}\label{eq:star-e}
 0\le e\le J+2,\qquad J\ge-2.
\end{equation}

\emph{Lengths far below $3n+d_n$.} By~\eqref{eq:star-J} the terms with $v$ in~\eqref{eq:star-second} are at most zero. Since $-2\le J<\frac32t$, we have $(1-\frac34t)J\le\frac32t$. With $e\le J+2$ and $E\le2t$ this leaves
\[
0\le\tfrac t4X+\tfrac72t+2 ,
\]
so $X\ge-22$. Hence $11d\ge3n-26\ge139$ and $t\ge d\ge13$. Also $11(n-3d)\ge2n+9$, so $n-3d\ge11$.

\emph{The remaining lengths.} If $J\ge2$, then~\eqref{eq:star-e}, $X\le1$ and $E\le8$ bound the right side of~\eqref{eq:star-second} by
\[
 \tfrac t4+\bigl(1-\tfrac34t\bigr)J+10\le12-\tfrac54t<0 .
\]
Thus $-2\le J\le1$. Use $vJ-2v^2\le-v$, $e\le J+2$ and $(1-\frac34t)J\le\frac32t-2$ in~\eqref{eq:star-second} to get
\begin{equation}\label{eq:star-loss}
 D+zA+(\tfrac32t+1)v+\tfrac92tw\le\tfrac74t+E .
\end{equation}
Since $E\le8$ and $t\ge13$, we have $w=0$ and $v\le1$. Also~\eqref{eq:star-first} gives $tr/2\ge-e-E\ge-11$, so the integer $r$ is at least $-1$. Equivalently $4d\ge3t$.

By~\eqref{eq:count}, $J=2t+d+2-n+2v+2z\le1$. Therefore
\[
 n\ge2t+d+1+2v+2z,\qquad \gamma\ge3t+2d+2 .
\]
It follows that $A\ge3t+2>\frac74t+8$, so~\eqref{eq:star-loss} forces $z=0$. We now have
\[
u=n-1-2t+d-v\ge2d+v>t,\qquad
2a=J+n-3d-2-2v\ge5 .
\]

\emph{The two integer constraints.} By Lemma~\ref{lem:dominance}, a $2$-leaf starting after $c_1$ must start by turn $2$. If $c_1\le2$, all $a\ge3$ starts would have to fit in the first two turns. Thus $c_1\ge3$, every $2$-leaf starts before it, and $c_1\ge4$. If $E>0$, then $c_1\le5$ and at most one earlier slot remains for a $4$-leaf. In particular $E\le2$.

Suppose all $u$ leaves start after $c_1$. Each has turns $c_1<x<y<\gamma<q$. Lift $c_1$ to the top and $\gamma$ just below $y$, preserving own scores by Lemma~2.2 of \citet{AnholcerEtAlDrafts}. Removing $c_3$ gives
\[
 m+(m-y)\le3(m+1)-x-y-q,\qquad q\le m+2-c_1 .
\]
Even the $u$ largest positions up to this bound lose $(c_1-2)u$ relative to the last $u$ positions in the word. Hence $D\ge(c_1-2)u>2t>\frac74t+2$, contradicting~\eqref{eq:star-loss}.

Some such leaf therefore starts before $c_1$. For the arc from the centre to this leaf, $I_{1,2}\ge1$ in $(W_2)$. This improves $\gamma+c_3\le m+5$ to $\gamma+c_3\le m+3$, giving $0\le e\le J\le1$. If $v=1$, the right side of~\eqref{eq:star-second} is now at most $\frac t4-\frac32t-2+2<0$, since $2-\frac34t<0$. Hence $v=0$. Now $2a=J+n-3d-2\ge n-2-3d$. By~\eqref{eq:star-first}, $tr/2\ge-e-E\ge-3$, so $t\ge13$ forces $r\ge0$, or $3a\le d-1$. Thus $a$ satisfies~\eqref{eq:dn}, contradicting $d<d_n$.
\end{proof}

\clearpage
\section{The snake draft through 92 rounds}\label{app:snake}

\begin{proof}[Proof of the $92$-round assertion in Theorem~\ref{thm:sharp}]
For one or two rounds the snake already guarantees EFX. Fix $3\le T\le92$ and let $h=H_G(T)$. A budget $j\ge T-1$ leaves at most one item in a target bundle. Each agent's chronological floor is at least $n\binom T2+T\ge nT$, so every such budget suffices. We may therefore take $h+1\le T-2$.

For $j\le T-2$ put
\[
F(j)=n\binom{j+1}2-(n-2)(T-j)-(n-1)\lfloor j/2\rfloor-\varepsilon,
\]
with $\varepsilon$ as in Theorem~\ref{thm:snake} for budget $j$. It suffices to show $F(h+1)\ge0$ on $K_n$. By monotonicity we may also test any smaller budget. From~\eqref{eq:sharp-lower},
\[
(n-2)(T-h)\le\frac{n+2}{n+1}\left(n\binom{h+1}2+n-2\right)-\frac{2h}{n+1}.
\]
Substitute this in $F(h+1)$ and use $\varepsilon\le1$. Separating the two parities of $h$ gives
\begin{align*}
2(n+1)F(h+1)\ \ge\ &(h+1)\bigl((n+1)^2-nh\bigr)+4h-4n+2\\
&+(n^2-1)\mathbf 1_{\{h\ {\rm even}\}} .
\end{align*}
The first line on the right is concave on $[0,n+2]$ with positive endpoint values $(n-1)^2+2$ and $n+13$.

Suppose $h\ge n+3$. For $n\ge7$ use $j=n+4$. Since $T\le92$,
\[
F(j)\ge \tfrac n2j^2+(n-\tfrac32)j-92(n-2)-1.
\]
At $j=n+4$ and $n=7+x$ the right side is $23+62x+31x^2/2+x^3/2>0$.

For $3\le n\le6$ take $h=n+3$ first. At $n=3,5$ the parity bound above gives $8,2$, respectively. At $n=4$,~\eqref{eq:sharp-lower} gives $T\le74$. We have $F(8)=0$ at $T=74$ since $\varepsilon=0$, and $F(8)>0$ for $T\le73$ even using $\varepsilon\le1$. At $n=6$,~\eqref{eq:sharp-lower} gives $T\le86$, so $F(10)\ge330-4(86-10)-25-1=0$. For $h\ge n+4$ it suffices to use $j=n+5$. Substituting $T\le92$ and $\varepsilon\le1$ in the definition of $F(j)$ gives lower bounds $15,1,8,46$ for $n=3,4,5,6$, respectively.

For sharpness let $n=4$, $T=93$, and let $\{1,4\}$ be the only edge. The word
\[
(1432)^{55}(4132)^{30}(1432)^8
\]
works with $h=8$. In Lemma~\ref{lem:rounds} we have $K=85$, $C=144$, and $(A_{ij},R_{ij},S_i)$ equals $(30,168,0)$ on $1\to4$ and $(55,108,8)$ on $4\to1$. The defects are $-1$ and $-3$. A budget of seven would force $T\le74$, so the optimum is eight. Both endpoints of the snake have neighbours and its criterion at nine reads $180\ge181$, which fails. Ten removals suffice.
\end{proof}

\end{appendices}

\clearpage
\pdfbookmark[1]{References}{bib.start}
\begingroup
\renewcommand{\bibfont}{\normalsize\interlinepenalty=10000\relax}
\setlength{\bibsep}{6pt plus 1pt minus 1pt}
\bibliographystyle{plainnat}
\bibliography{first_in_last_out_v3}
\endgroup

\end{document}